\documentclass{amsart}
\usepackage{graphicx} 
\usepackage{xcolor}
\usepackage{amsmath}
\usepackage{amssymb}
\usepackage{amsthm}

\newcommand{\bbz}{\mathbb{Z}}
\newcommand{\bbq}{\mathbb{Q}}
\newcommand{\bbr}{\mathbb{R}}

\newcommand{\cB}{\mathcal{B}}

\newcommand{\cP}{\mathcal{P}}

\newcommand{\ba}{\boldsymbol{a}}
\newcommand{\bb}{\boldsymbol{b}}
\newcommand{\bc}{\boldsymbol{c}}

\newcommand{\bn}{\boldsymbol{n}}

\newcommand{\bu}{\boldsymbol{u}}
\newcommand{\bv}{\boldsymbol{v}}

\newcommand{\bw}{\boldsymbol{w}}
\newcommand{\bx}{\boldsymbol{x}}
\newcommand{\by}{\boldsymbol{y}}
\newcommand{\bz}{\boldsymbol{z}}
\newcommand{\spn}{\text{span}}

\newcommand{\bzero}{\boldsymbol{0}}
\newcommand{\bone}{\boldsymbol{1}}

\newcommand{\gl}{\text{GL}}

\newcommand{\lcm}{\text{lcm}}

\newcommand{\comment}[1]{}

\newtheorem{thm}{Theorem}

\newtheorem{lem}{Lemma}
\newtheorem{prop}{Proposition}

\newcommand{\vol}{\mathrm{Vol}}

\newcommand{\conv}{\mathrm{conv}}
\newcommand{\cone}{\mathrm{cone}}

\title{Counting the number of primitive extensions in a rational polytope}
\author{Maxwell Forst}
\begin{document}
\begin{abstract}
  A set of integer vectors \(\{\ba_1, \ldots, \ba_k\}\) is primitive if there exist integer vectors \(\{\bb_{k+1}, \ldots, \bb_{n}\}\) so that the augmented set \(\{\ba_1, \ldots, \ba_k,\bb_{k+1}, \ldots, \bb_{n}\}\) is a basis for \(\bbz^n\).
  In this paper we count the number of ways to choose \(\bz\) from the interior of \(t\mathcal{P}\) as \(t \rightarrow \infty\) when \(\mathcal{P}\) is a polytope with rational vertices so that \(\{\ba_1, \ldots, \ba_k, \bz\}\) is a primitive set.
  We do this by examining the Ehrhart function of \(\mathcal{P}\) and relating it to the number of primitive points in \(t\mathcal{P}\).
  Additionally we improve the existing estimates of the number of primitive points in \(t\mathcal{P}.\)
\end{abstract}
\maketitle

\section{Introduction}
\newcommand{\lst}[3]{#1_{#2}, \ldots, #1_{#3} }
\newcommand{\wlst}[3]{#1_{#2} \wedge \ldots \wedge #1_{#3}}
A set of points \(\{\lst{\ba}{1}{k}\} \subset \bbz^n\) with \(k\leq n\) is called \emph{primitive} if it can be extended to a basis of the lattice \(\bbz^n\) in the sense that there exists \(\{\lst{\bb}{k+1}{n}\} \subset \bbz^n\) so that 
\begin{equation*}
  \bbz^n = \spn_\bbz \{\lst{\ba}{1}{k},\lst{\bb}{k+1}{n}\}.
\end{equation*}
For a single point \(\bx = (\lst{x}{1}{n})^T\) in \(\bbz^n\), \(\bx\) is primitive if and only if 
\begin{equation*}
  \gcd(\bx)= \gcd(\lst{x}{1}{n}) = 1.
\end{equation*}
Primitive points are also called visible points as the line segment connecting a primitive point \(\bx\) to the origin contains no lattice points other than \(\bx\) and \(\bzero\).

\newcommand{\polyP}{\cP}
\newcommand{\rcount}[1]{\text{R}_{#1}}
\newcommand{\boxB}{\cB}
\newcommand{\setS}{S}
\newcommand{\bigo}{O}

Let \(\boxB =\{\bx \in \bbr^n: |\bx| \leq 1\}\) where \(|\cdot|\) is the sup-norm, be the box of side length \(2\) centered at the origin.
In a previous paper with L. Fukshansky \cite{forstFukshanskyCounting}, we attempted to count the number of ways to extend a primitive set \(\{\lst{\ba}{1}{k}\}\subset \bbz^n\) with \(k<n\) to a primitive set \(\{\lst{\ba}{1}{k},\bb\}\) by selecting a point \(\bb\) in \(t\boxB \cap \bbz^n\) for \(t>0\).

In particular, for a polytope \(\polyP \subset \bbr^n\) and any primitive set \(\setS = \{\lst{\ba}{1}{k}\}\) let
\begin{equation*}
  \rcount{\setS, \polyP} (t) = \# \{\bx \in t\polyP \cap \bbz^n : \{\bx\} \cup \setS \text{ is primitive}\}
\end{equation*}
count the number of ways to extend \(\setS\) to a primitive set of \(k+1\) points by selecting a point in \(t \polyP \cap \bbz^n\).

For functions \(f, g\) we will say that \(f(x)=\Theta(g(x))\) if \(f(x) = \bigo(g(x))\) and \(g(x) = O(f(x))\).
Then, in \cite{forstFukshanskyCounting} we were able to show:
\begin{prop}\label{forst_fukshansky_prop}
  Let \(S = \{\lst{\ba}{1}{k}\} \subset \bbz^n\) be a primitive set of vectors with \(k<n\).
  Then,
  \begin{enumerate}
    \item if \(k < n-1\), then \(\rcount{S,\boxB}(t) = \Theta(t^n)\) as \(t \rightarrow \infty\),
    \item if \(k=n-1\), then \(\rcount{S,\boxB}(t) = \Theta(t^{n-1})\) as \(t \rightarrow \infty\).
  \end{enumerate}
  As a result, for any \(1 \leq j < n-k\) there exist \(\Theta(t^{jn})\) collections of vectors \(\lst{\bb}{1}{j} \in \bbz^n\) with \(|\bb_i| \leq t, 1 \leq i \leq j\), such that \(\{\lst{\ba}{1}{k}, \lst{\bb}{1}{j}\}\) is again primitive.
  Further, there are \(\Theta(t^{n^2-nk-1})\) such collections \(\lst{\bb}{1}{n-k}\) so that
  \begin{equation*}
    \bbz^n = \spn_\bbz\{\lst{\ba}{1}{k}, \lst{\bb}{1}{n-k}\},
  \end{equation*}
  where constants in the \(\Theta\) expressions depend on \(S, n\) and \(k\).
\end{prop}

This result is a generalization of a well known fact about primitive points.
Let
\begin{equation*}
  \rcount{\polyP}(t) = \rcount{\emptyset, \polyP}(t) = \#\{\bx \in t\polyP \cap \bbz^n : \bx \text{ is primitive}\}. 
\end{equation*}
For the box \(\boxB\), it is well known that \(\rcount{\boxB}(t)\) is approximately \(\frac{2^n}{\zeta(n)} t^n = \frac{1}{\zeta(n)}\vol(t\polyP)\) where \(\zeta\) is the Riemann zeta function.
This seems to have been first proven by E. Ces\'aro in 1884 but has been independently rediscovered several times (see \cite{mazeRosenthalWagnerDensity} for the references).
More specifically, a result of \cite{nymannProbability} asserts that \(\rcount{\boxB}(t) = \frac{2^n}{\zeta(n)} t^n + \bigo(t^{n-1}) + \bigo(t \ln t)\).
More generally, H. Li was able to show in \cite{hanFrobenius}:
\begin{prop}\label{li_prop}
  Let \(\polyP \subset \bbr^n\) be a simply connected polytope.
  Then
  \begin{equation*}
    \rcount{\polyP}(t) = \frac{\vol(\polyP)}{\zeta(n)} t^n + \bigo(t^{n-1+\kappa})
  \end{equation*}
  where \(\kappa > 0\).
\end{prop}
Proposition \ref{li_prop} is a consequence of Theorem 4 of \cite{hanFrobenius}. Li's result is actually more general as it applies to any bounded simply connected body with what Li describes as a "thin" boundary.

We say a polytope \(\polyP\) is a \emph{rational polytope} if all of the vertices of \(\polyP\) are elements of \(\bbq^n\).
The goal of this paper is to prove a version of Proposition \ref{forst_fukshansky_prop} for arbitrary rational polytopes while also providing sharper bounds.
Our first step in doing so is to consider \(\rcount{S, \polyP}\) in the case where \(S = \emptyset\).
\begin{thm}\label{main1}
  Let \(\polyP\) be a rational polytope with non-zero volume. Then 
  \begin{equation}\label{main1_eq}
    \rcount{\polyP}(t) = \frac{\vol(\polyP)}{\zeta(n)}t^n + \bigo(t^{n-1})+ \bigo(t \ln t).
  \end{equation}
\end{thm}

Theorem \ref{main1} is less general than Proposition \ref{li_prop}, but gives a sharper bound and can thus be seen as a refinement of Proposition \ref{li_prop} in the special case of rational polytopes.

\newcommand{\ehrh}[1]{L_{#1}}
\newcommand{\floor}[1]{\left\lfloor #1\right\rfloor}
We prove Theorem \ref{main1} by establishing a relationship between \(\rcount{\polyP}\) and the Ehrhart function of the polytope \(\polyP\).
For a polytope \(\polyP\) let 
\begin{equation*}
  \ehrh{\polyP}(t) = \#(t\polyP \cap \bbz^n)
\end{equation*}
be the \emph{Ehrhart function} of \(\polyP\).
It should be noted that we are using a slightly atypical definition of the Ehrhart function as we allow \(\ehrh{\polyP}(t)\) to be evaluated at positive real values of \(t\).
We do this so that
\begin{equation}\label{ehr_scale}
    \ehrh{d\polyP}(t) = \ehrh{\polyP}(dt).
\end{equation}

For a special class of polytopes that we refer to as primitive polytopes, the relation between \(\rcount{\polyP}\) and \(\ehrh{\polyP}\) gives explicit upper and lower bounds on \(\rcount{\polyP}\).
We give the full description of primitive polytopes in Section \ref{sec5} but one property of primitive polytopes is that they have integer vertices and thus their Ehrhart functions are polynomials when \(t\) is restricted to integer values.

\begin{thm}\label{main2}
  Let \(\polyP\) be a primitive polytope with Ehrhart function
  \begin{equation*}
    \ehrh{\polyP}(t) = a_n\floor{t}^n + \cdots + a_1\floor{t}+a_0
  \end{equation*}
  where \(a_n= \vol(\polyP)\). Then
  \begin{equation*}
    \rcount{\polyP}(t) \leq \frac{a_n}{\zeta(n)}\floor{t}^n + \cdots + \frac{a_2}{\zeta(2)}\floor{t}^2 + a_1(1 + t\ln t) + t\sum_{d=2}^n a_d(d-1)t + a_0
  \end{equation*}
  and
  \begin{equation*}
    \rcount{\polyP}(t) \geq \sum_{d=2}^n a_d \sum_{k=0}^{d-2}\left(\binom{d}{k} \frac{(t+1)^{d-k}}{\zeta(d-k)}(-1)^k - f(t,d)\right) + g(t),  
  \end{equation*}
  where \[f(t,d) = -d2^{d-1} - d + d\ln t - t\] and \[g(t) = -a_1(t+1)(1 + \ln t) - t +a_0.\]
\end{thm}

The class of primitive polytopes is fairly restrictive but does include some important polytopes.
Most notably, the box \(\boxB\) as well as the cross polytope
\begin{equation*}
  \mathcal{C} = \{\bx \in \bbr^n: |\bx|_1 \leq 1\},
\end{equation*}
where \(|\cdot|_1\) is the L1 norm, are both primitive polytopes.

We use Theorem \ref{main1} to bound \(\rcount{S, \polyP}\) when \(S\) is a primitive set of points with \(|S| = k < n-1\).

\begin{thm}\label{main3}
  Let \(\polyP\) be a rational polytope with non-zero volume and let \(\setS = \{\ba_1, \ldots, \ba_k\} \subset \bbz^n\) be a primitive set with \(k < n-1.\)
  Then
  \begin{equation*}
    \rcount{\setS, \polyP}(t) = \frac{\vol(\polyP)}{\zeta(n-k)}t^n + \bigo(t^{n-1}) + \bigo(t\ln t).
  \end{equation*}
\end{thm}

As can be seen in Proposition \ref{forst_fukshansky_prop}, the case where \(|S| = n-1\) is fundamentally different from the previous cases.
When \(|S| = n-1\), \(\rcount{S, \polyP}\) does not depend directly on the volume of \(\polyP\).
Instead, it depends on the area of the cross-section \(\polyP \cap \spn_\bbr (S)\).
We will discuss the \(|S| = n-1\) case more in Section \ref{sec7}.

This paper is organized as follows:
In Section \ref{sec2} we establish our notation and review the basic properties of lattices and polytopes.
In Section \ref{sec3} we review the properties of primitive sets of points.
In Section \ref{sec4} we discuss the Ehrhart functions of simplexes.
In particular we prove an expression for the Ehrhart functions of a particular class of simplexes which we refer to as quasi-primitive simplexes.
In Section \ref{sec5} we discuss how to decompose a polytope into a union of simplexes in what is know as a triangulation.
In Section \ref{sec6} we establish the relationship between \(\ehrh{\polyP}\) and \(\rcount{\polyP}\) using one of the Möbius inversion formulas.
We then prove Theorems \ref{main1} and \ref{main2}.
Finally, in Section \ref{sec7} we prove Theorem \ref{main3} using a similar technique.

\section{Background and Notation}\label{sec2}

\newcommand{\be}{\textbf{e}}
Throughout this paper let \(\lst{\be}{1}{n}\) be the standard basis vectors in \(\bbr^n\) and \(\bzero\) be the zero vector in \(\bbr^n\).
Sums/products between sets will always be Minkowski sums/products.
We will freely associate points in \(\bbr^n\) with the vector pointing to it.
For an affine space \(V \subseteq \bbr^n\) we will write \(\vol_V(S)\) for the Jordan volume of any \(S \subseteq V\).
When \(V = \bbr^n\) we will simply write \(\vol(S) = \vol_{\bbr^n}(S)\).

A vector in \(\bbr^n\) is an \emph{integer vector} if it has integer coordinates with respect to the standard basis and a \emph{rational vector} if it has rational coordinates.
The \(\gcd\) of an integer vector is defined as the \(\gcd\) of its coordinates.
Likewise, the \(\gcd\) of an integer matrix is defined as the \(\gcd\) of its entries.

We use \(\wedge\) to denote the Grassmann/exterior wedge product on \(\bbr^n\).
For \(\lst{\bv}{1}{k} \in \bbr^n\) we will view 
\begin{equation*}
  \bw = \bv_1 \wedge \cdots \wedge \bv_k
\end{equation*}
as the vector of the \(\binom{n}{k}\) Plücker coordinates of the matrix \(A = [\bv_1 \ldots \bv_k]\), \textit{i.e.}, \(\bw\) is the vector of the determinants of the \(k\times k\) minors of \(A\).
When \(k=n-1\) we can embed \(\bw\) into \(\bbr^n\) via the Hodge star \(\star\) which maps
\begin{equation*}
  \star (\be_1 \wedge \cdots \wedge \be_{j-1} \wedge \be_{j+1} \wedge \cdots \wedge \be_n) = (-1)^j \be_j
\end{equation*}
for each \(1 \leq j \leq n\).

We will now recall some basics from lattice theory.
For a complete account of lattices see \cite{gruberLekkerkerkerGeometry}.
A lattice \(\Lambda\) is a discrete co-compact sub-group of a \(k\)-dimensional Euclidean vector space \(V\subseteq \bbr^n\).
Any such lattice can be expressed as 
\begin{equation*}
  \Lambda = \spn_\bbz\{\lst{\ba}{1}{k}\} = \{c_1\ba_1 + \cdots + c_k \ba_k: c_i \in \bbz, 1 \leq i \leq k\},
\end{equation*}
where \(\{\lst{\ba}{1}{k}\}\) is a linearly independent subset of \(V\) called a \emph{basis} for \(\Lambda\).

\noindent
Alternatively,
\begin{equation*}
  \Lambda = A\bbz^k
\end{equation*}
where \(A = [\lst{\ba}{1}{k}]\) is a \emph{basis matrix} for \(\Lambda\).

\newcommand{\rnk}{\text{rank}}
Bases of \(\Lambda\) are not unique. 
Given a basis \(A_1\) for \(\Lambda\) and any \(U_1 \in \gl_k(\bbz)\) then \(A_1U_1\) is also a basis matrix.
Moreover, for any other basis matrix \(A_2\) there is an element \(U_2 \in \gl_k(\bbz)\) such that \(A_2 = A_1 U_2\).
The number of basis elements of \(\Lambda\) is called the rank of the lattice and if \(\Lambda \subset \bbr^n\) has \(\rnk(\Lambda) = n\) we say \(\Lambda\) is full rank.
The determinant of \(\Lambda\) is defined as \(\det(\Lambda) = \sqrt{\det(A^TA)}\) where \(A\) is any basis matrix for \(\Lambda\).

\newcommand{\setF}{\mathcal{F}}
If \(\Lambda\) is a lattice in \(\bbr^n\) and \(V = \spn_\bbr(\Lambda)\), then a fundamental domain for \(\Lambda\) is a set \(\setF \subset V\), such that \(\setF\) is a set of coset representatives for the quotient \(V / \Lambda\).
Thus, for any \( \bz \in V\) there is a unique \( \bx \in \setF\) and a unique \(\by \in \Lambda\) such that \( \bz = \bx + \by\).
If \(\setF\) is taken to be a Jordan measurable set then \(\vol_V(\setF) = \det(\Lambda)\).
For this reason \(\det(\Lambda)\) is also called the \emph{co-volume} of \(\Lambda\).
If \(A \in \bbr^{n \times k}\) is a basis matrix for \(\Lambda\), then \(A [0,1)^k\) is one such fundamental domain for \(\Lambda\).
Fundamental domains of this type are called \emph{fundamental parallelepipeds}.

A sub-lattice \(\Omega \subset \Lambda\) is said to be \emph{saturated} in \(\Lambda\) if
\begin{equation*}
    \Omega = \spn_\bbr (\Omega) \cap \Lambda,
\end{equation*}
or equivalently if \(\Lambda /\Omega\) is a torsion free group.
When \(\Omega\) is a saturated sub-lattice of \(\Lambda\) we say \(\Lambda\) is an \emph{extension} of \(\Omega\).

We next recall some basic definitions of polytopes. For a more thorough account see \cite{gruenbaumPolytopes}.
Let \(S\) be a bounded subset of \(\bbr^n\) and let 
\begin{equation*}
  \conv(S) = \{t \ba + (1-t)\bb : \ba,\bb \in S, 0 \leq t \leq 1\},
\end{equation*}
denote the \emph{convex hull} of \(S\).
Likewise, let
\begin{equation*}
  \cone(S) = \{t_1\ba_1 + \ldots + t_k\ba_k: \ba_i \in S, t_i \geq 0, 1 \leq i \leq k\},
\end{equation*}
denote the cone spanned by \(S\).

\newcommand{\inter}{\text{int}}
We say \(\polyP \subset \bbr^n\) is a \emph{convex polytope} when \(\polyP = \conv(S)\) for some finite set \(S\).
If \(S\) is minimal in the sense that removing any element of \(S\) changes \(\polyP\) then \(S\) is the set of \emph{vertices} of \(\polyP\).
If  \(S \subset \bbq^n\) then we say \(\polyP\) has \emph{rational vertices} or that \(\polyP\) is a \emph{rational polytope}.
Likewise, if \(S \subset \bbz^n\) then we say \(\polyP\) has \emph{integer vertices}.
Unless otherwise noted, we will assume all polytopes are closed sets.
We will denote the interior of \(\polyP\) by \(\inter(\polyP)\) and the boundary of \(\polyP\) by \(\partial \polyP\).

Convex polytopes can also be described as a finite intersections of half spaces.
For any convex polytope \(\polyP\) there exist \(\lst{\bv}{1}{k} \in \bbr^n\) and \(\lst{w}{1}{k}\) with \(k< \infty\) such that 
\begin{equation}\label{facet_eq}
  \polyP = \bigcap_{i=1}^k \{\bx \in \bbr^n : \bx \cdot \bv_i \leq w_i, 1 \leq i \leq k\}.
\end{equation}
In fact, any such bounded finite non-empty intersection of half-spaces is a convex polytope and there is a unique set of vertices \(\lst{\bv}{1}{j}\) that describes \(\polyP\).
Equation \eqref{facet_eq} is called the \emph{facet description} of \(\polyP\) and \(\polyP = \conv(S)\) is called the \emph{vertex description}.
It is well known that these two descriptions are equivalent \cite{gruenbaumPolytopes}.
We define an arbitrary \emph{polytope} to be a connected finite union of convex polytopes.

A set \(\polyP \subset \bbr^n\) is said to be \emph{radially convex} if for any \(\bv \in \polyP\) then \(t\bv\) is also in \(\polyP\) for any \(0 \leq t \leq 1\).
A convex polytope \(\polyP\) is radially convex if \(\bzero \in \polyP\).

Ehrhart's famous theorems state that if \(\polyP \subseteq \bbr^n\) is an integer polytope with non-zero volume then
\begin{equation}\label{ehrhart1}
  \ehrh{\polyP}(\floor{t}) = a_n \floor{t}^n + \ldots + a_1\floor{t} + a_0,
\end{equation}
where \(\lst{a}{n}{0}\) are integers with \(a_n = \vol(\polyP)\).
Moreover, if \(\polyP\) is a rational polytope with non-zero volume then 
\begin{equation}\label{ehrhart2}
  \ehrh{\polyP}(\floor{t}) = c_n(\floor{t})\floor{t}^n + \ldots + c_1(\floor{t})\floor{t} + c_0(\floor{t})
\end{equation}
where each \(c_i\) is a periodic function that takes integer values \cite{ehrhartPolyedres}.
The floor function is necessary in equations \eqref{ehrhart1} and \eqref{ehrhart2} for this paper as we are allowing \(\ehrh{\polyP}\) to accept positive real values.
For \(a \in \bbz\) with \(a<0\)
\begin{equation*}
  \ehrh{\polyP}(-a)= (-1)^n(c_n(a)a^n + \ldots + c_1(a)a + c_0(a)) = \inter(a\polyP) \cap \bbz^n.
\end{equation*}
This is property is called Ehrhart-Macdonald reciprocity \cite{ehrhartReciprocite, macdonaldPolynomials}.

\section{Properties of primitive points}\label{sec3}
There is simple but powerful tool to determine if a set \(\setS = \{\lst{\ba}{1}{k}\} \subseteq \bbz^n\) is a primitive set: \(\setS\) is primitive if and only if 
\begin{equation}\label{quillen-suslin}
  \gcd(\ba_1\wedge \ldots \wedge \ba_k) = 1.
\end{equation}
Criterion \eqref{quillen-suslin} follows directly from Lemma 2 of  \cite[p. 15]{casselsGeometry} and is recorded in \cite{mazeRosenthalWagnerDensity} as the PID version of the Quillen--Suslin theorem.
An \(n \times k\) integer matrix \(A\) with \(k < n\) can be extended to an element of \(\gl_n(\bbz)\) if there exist an \(n \times n-k\) integer matrix \(B\) so that the augmented matrix \([A B] \in \gl_n(\bbz)\).
In the language of matrices, Criterion \eqref{quillen-suslin} says \(A\) can be extended to an element of \(\gl_n(\bbz)\) if and only if the determinants of the \(k \times k\) minors of \(A\) have \(\gcd\) equal to \(1\).

An important consequence of Criterion \eqref{quillen-suslin} is that primitivity is preserved by the action of \(\gl_n(\bbz)\).

\begin{lem}\label{prim_pres}
  Let \(\{\lst{\ba}{1}{k}\} \subset \bbz^n\) with \(k \leq n\) be a primitive set of vectors.
  Then for any \(U \in \gl_n(\bbz)\) the set \(\{\lst{U\ba}{1}{k}\}\) is a primitive set of vectors.
  Moreover, if
  \begin{equation*}
    A = [\ba_1 \ldots \ba_k]
  \end{equation*}
  then for any \(V \in \gl_k(\bbz)\), the set of columns of the matrix \(AV\) is also primitive.
\end{lem}
\begin{proof}
  Let 
  \begin{equation*}
    V^* = \begin{bmatrix} V & 0 \\ 0 & I_{n-k} \end{bmatrix}
  \end{equation*}
  where \(I_{n-k}\) is the \(n-k \times n-k\) identity matrix.
  The set \(\{\lst{\ba}{1}{k}\}\) is primitive if and only if the matrix \(A\) can be extended to an element of \(\gl_n(\bbz)\) and thus if and only if there exists an \(n \times n-k\) matrix \(B\) so that \([A \  B] \in \gl_n(\bbz)\).
  Since \(U\) and \(V^*\) are in \(\gl_n(\bbz)\) then \(U[A \  B]\) and \([A \  B]V^*\) are in \(\gl_n(\bbz)\) if and only if \([A \  B]\) is in \(\gl_n(\bbz)\).
  Thus \(UA\) and \(AV\) can be extended to elements of \(\gl_n(\bbz)\) if and only if \(A\) can be extended to an element of \(\gl_n(\bbz)\), which is equivalent to the statement of the lemma by Criterion \eqref{quillen-suslin}.
\end{proof}

An immediate consequence of Lemma \ref{prim_pres} is that the left action of \(\gl_n(\bbz)\) preserves both \(\ehrh{\polyP}\) and \(\rcount{\polyP}\).

\begin{lem}\label{count_pres}
  Let \(\polyP \subset \bbr^n\) be a polytope and let \(A \in \gl_n(\bbz)\).
  Then for any \(t\geq 0\)
  \begin{equation*}
    \ehrh{A\polyP}(t) = \ehrh{\polyP}(t)
  \end{equation*}
  and
  \begin{equation*}
    \rcount{A\polyP}(t) = \rcount{\polyP}(t).
  \end{equation*}
\end{lem}
\begin{proof}
  This follows immediately from Lemma \ref{prim_pres} and the fact that \(\bx \in \bbz^n\) if and only \(A\bx \in \bbz^n\).
\end{proof}

\newcommand{\prim}{\text{Pr}}
For any \(\setS \subseteq \bbr^n\) define 
\begin{equation*}
  \prim(S) = \{\bx \in S \cap \bbz^n: \bx \text{ is primitive}\}.
\end{equation*}
Since \(\prim(\bbz^n)\) is the set of all integer lattice points with \(\gcd\) equal to \(1\),
\begin{equation}\label{prim_des}
  \prim(\bbz^n) = (\bbz^n\setminus \{\bzero\}) \setminus \bigcup_{d=2}^\infty d\bbz^n.
\end{equation}
The expression will allow us establish a relationship between \(\ehrh{\polyP}\) and \(\rcount{\polyP}\) starting with a particular class of polytopes which we refer to as reduced.

A radially convex polytope \(\polyP\) is said to be a \emph{reduced polytope} if 
\begin{equation*}
  \ehrh{\polyP}(t) = \ehrh{\polyP}(\floor{t})
\end{equation*}
for any \(t \geq 0\) and
\begin{equation*}
  \ehrh{r\polyP}(t) \neq \ehrh{r\polyP}(\floor{t})
\end{equation*}
for any integer \(r > 1\).
In other words \(\polyP\) is reduced if \(\ehrh{\polyP}(t)\) only increases at integer values of \(t\) and the values of \(t\) where \(\ehrh{\polyP}(t)\) increases are not contained in any proper ideal of \(\bbz\).
Notice, \(\prim(t\polyP) \subseteq t\polyP \cap \bbz^n\) and thus if \(\polyP\) is reduced then \(\rcount{\polyP}(t) = \rcount{\polyP}(\floor{t})\).

\begin{lem}\label{mobius_lem}
  Let \(\polyP\) be a reduced polytope in \(\bbr^n\) with non-zero Jordan volume.
  Then for any \(t \geq 0\)
  \begin{equation}\label{invlem_eq1}
    \ehrh{\polyP}(t)-1 = \ehrh{\polyP}(\floor{t}) -1 = \sum_{\ell=0}^t \rcount{\polyP}\floor{t/\ell},
  \end{equation}
  and thus
  \begin{equation}\label{invlem_eq2}
    \rcount{\polyP}(t) = \rcount{\polyP}(\floor{t}) = \sum_{\ell=1}^t \mu(\ell) (\ehrh{\polyP}(\floor{t/\ell})-1),
  \end{equation}
  where \(\mu\) is the Möbius function.
\end{lem}
\begin{proof}
  Let \(\bx \in (t\polyP \cap \bbz^n) \setminus \{\bzero\}\).
  Since every non-zero integer vector is either primitive or an integer multiple of a primitive point, \(\bx = \gcd(\bx) \by\) where \(\by\) is a primitive point.
  Since \(\polyP\) is reduced and therefore radially convex, then  \(\by \in \polyP\).
  
  We will first show that \(\gcd(\bx) \leq \floor{t}\).
  Suppose that \(\gcd(\bx) > t\).
  Since \(\bx = \gcd(\bx) \by \in t\polyP\), then \(\by \in \frac{t}{\gcd(\bx)} \polyP\).
  However since \(\gcd(\bx) > t\) and \(\polyP\) is reduced, \(\by\) must be in \(0\polyP\) and the only point in \(0\polyP\) is the zero vector.
  This contradicts that \(\bx \neq \bzero\).
  Thus for any \(\bx \in t\polyP\), \(\gcd(\bx) \leq t\) and since \(\gcd(\bx)\) is an integer, \(\gcd(\bx) \leq \floor{t}\).

  Then, since \(\polyP\) is reduced
  \begin{align*}
    \ehrh{\polyP}(t) -1 &= \#((t\polyP \cap \bbz^n) \setminus \{\bzero\})\\
    &= \#\left(\bigsqcup_{\ell=1}^t\{\bx \in t\polyP \cap \bbz^n: \gcd(\bx) =\ell\}\right)\\
    &= \sum_{\ell=1}^t \#\{\bx \in (t/\ell)\polyP \cap \bbz^n: \gcd(\bx) = 1\}\\
    &= \sum_{\ell=1}^t \rcount{\polyP}(t/\ell) = \sum_{\ell=1}^t
    \rcount{\polyP}(\floor{t/\ell}),
  \end{align*}
  which proves Equation \eqref{invlem_eq1}.
  Equation \eqref{invlem_eq2} then follows from the Möbius inversion formula.
\end{proof}

\section{Primitive and quasi-primitive simplexes}\label{simp_section}\label{sec4}

\newcommand{\simpS}{\mathcal{S}}

A \(k\)-\emph{simplex} in \(\bbr^n\), with \(k\leq n\),  is a polytope of the form \(\conv\{\lst{\ba}{0}{k}\}\) where \(\{\lst{\ba}{0}{k}\}\) is an affinely independent set of vectors.
One aspect of simplexes that makes them easy to work with is that they have known volume.
If \(\simpS = \conv \{\lst{\ba}{0}{k}\}\) is a \(k\)-simplex and \(V\) the affine space spanned by \(\lst{\ba}{0}{k}\), it is easy to show that
\begin{equation}\label{simp_vol_eq}
  \vol_V(\simpS) = \frac{1}{k!}\|(\ba_1-\ba_0)\wedge \cdots \wedge(\ba_k-\ba_0)\|.
\end{equation}

We will call a \(k\)-simplex \(\simpS\) \emph{radial} if \(\simpS = \conv(\bzero, \lst{\ba}{1}{k})\) for some linearly independent set \(\{\lst{\ba}{1}{k}\}\).
Radial simplexes can be thought of as an intersection of a half-space and a cone.
Let \(\simpS = \conv(\bzero, \lst{\ba}{1}{k})\) and let \(\bv \in \bbr^n\) such that \(\bv \cdot \ba_i = d\) for each \(1 \leq i \leq k\) and some fixed constant \(d\geq 0\).
Then 
\begin{equation*}
  \simpS = \cone(\lst{\ba}{1}{k}) \cap \{\bx \in \bbr^n: \bx \cdot\bv \leq d\}.
\end{equation*}
With this construction, scaling \(\simpS\) corresponds to shifting the position of half-space:
\begin{equation}\label{simp_dilate_eq}
  t\simpS = \cone(\lst{\ba}{1}{k}) \cap \{\bx \in \bbr^n: \bx \cdot \bv = td\}.
\end{equation}
When \(k= n \) there is a natural way to choose \(\bv\) by setting
\begin{equation}\label{cross_eq1}
  \bv = \star((\ba_2-\ba_1)\wedge \ldots \wedge (\ba_n-\ba_1)).
\end{equation}
Notice that we can always order \(\ba_1, \ldots, \ba_n\) so that \(\bv \cdot \ba_1 \geq 0\).
Thus, we can order \(\lst{\ba}{1}{n}\) so that
\begin{equation}\label{cross_eq2}
  \bv \cdot \ba_i = \det[\ba_i, (\ba_2-\ba_1), \ldots, (\ba_n-\ba_1)] = k! \vol(\simpS),
\end{equation}
for each \(1 \leq i \leq n\).
When \(\simpS\) has rational vertices, Equation \eqref{cross_eq2} can be used to identify reduced simplexes:

\begin{lem}\label{dilate_lem}
  Let 
  \begin{equation*}
    \simpS = \cone(\lst{\ba}{1}{n}) \cap \{\bx \in \bbr^n : \bv \cdot \bx \leq d\},
  \end{equation*}
  where \(\lst{\ba}{1}{n} \in \bbq^n\) and \(\bv\) is a primitive integer vector.
  Then \(\simpS\) is reduced if and only if \(d=1\).
\end{lem}
\begin{proof}
 First, consider the set \(\bv \cdot \bbz^n\).
 Since \(\bv\) is an integer lattice point \(\bv \cdot \bbz^n \subseteq \bbz\).
 Since \(\gcd(\bv) = 1\), by the Euclidean algorithm there exists some \( \by \in \bbz^n\) so that \(\bv \cdot \by = 1\).
 Since the action of \(\bv\) on \(\bbz^n\) is linear, we see that \( \bv\cdot\bbz^n = \bbz\).

 We will next show that \(\bv \cdot (\cone(\lst{\ba}{1}{n}) \cap \bbz^n) \subset \bbz\) is a set of positive integers not contained in any proper ideal of \(\bbz\).
 Since scaling each \(\ba_i\) by positive values does not change \(\cone(\lst{\ba}{1}{n})\), we can assume without loss of generality that each \(\ba_i\) is a primitive integer vector.
 Let \(\bv \cdot \ba_i = r_i\) for each \(1 \leq i \leq n\) and let \(r = \lcm(\lst{r}{1}{n})\).
 Let \(\bb_i = \frac{r}{r_i}\ba_i\) so that \(\bv \cdot \bb_i = r\) for each \(i\).
 Let
 \begin{equation*}
   A = [\lst{\bb}{1}{n}].
 \end{equation*}
 
 Since \(\{\lst{\ba}{1}{n}\}\) is a linearly independent set so is \(\{\lst{\bb}{1}{n}\}\). 
 Thus \(A\) is a full rank integer matrix.
 Then \(\Lambda = A \bbz^n\) is a full rank sub-lattice of \(\bbz^n\).
 Let \(\setF = A [0,1)^n\) be a fundamental parallelepiped for \(\Lambda\).
 Since \(\setF\) is a bounded subset of \(\bbr^n\), \(\setF \cap \bbz^n\) is a finite set.
 From the definition of a fundamental domain, \(\bbz^n = (\setF \cap \bbz^n) + \Lambda\).
 Thus,
 \begin{equation}\label{dilate_lem_eq1}
   \bbz = \bv \cdot (\setF \cap \bbz^n) + \bv \cdot A \bbz^n.
 \end{equation}
 Since \(\bv \cdot \bb_i = r\) for each \(i\),
 \begin{equation*}
   \bv \cdot A\bbz^n = r \bone \cdot \bbz^n,
 \end{equation*}
 where \(\bone\) is the vector of all ones.
 Since \(\bone\) is a primitive vector,
 \begin{equation*}
   \bv \cdot A\bbz^n = r \bone \cdot \bbz^n = r\bbz.
 \end{equation*}
 Substituting into \eqref{dilate_lem_eq1} gives
 \begin{equation*}
    \bbz = \bv \cdot (\setF \cap \bbz^n) + r\bbz,
 \end{equation*}
 which implies that \(\bv \cdot (\setF \cap \bbz^n)\) is a complete set of residues mod \(r\).
 
 Notice that \(\setF \subset \cone(\lst{\ba}{1}{n})\)
 Thus, \(\bv \cdot (\cone(\lst{\ba}{1}{n} ) \cap \bbz^n)\) is a subset of \(\bbz\) not contained in any ideal of \(\bbz\).
 
 By Equation \eqref{simp_dilate_eq}, 
 \begin{equation*}
   \ehrh{\simpS}(t) = \{x \in \bv \cdot (\cone(\lst{\ba}{1}{n}) \cap \bbz^n): \bv \cdot \bx \leq td\}.
 \end{equation*}
 Then the set values at which \(\ehrh{\simpS}(t)\) increases is \(\frac{1}{d}(\bv \cdot (\cone(\lst{\ba}{1}{n}) \cap \bbz^n)) \) and thus \(\simpS\) is reduced if and only if \(d=1\).
\end{proof}

An integer radial \(k\)-simplex \(\simpS = \conv(\bzero, \lst{\ba}{1}{k}) \subset \bbr^n\) is said to be a \emph{primitive simplex} if \(\{\lst{\ba}{1}{k}\}\) is a primitive set.
Primitive simplexes are particularly useful due to the following:
\begin{lem}\label{primsimp_lem}
  A primitive \(n\)-simplex \(\simpS\) in \(\bbr^n\), is a reduced polytope and has Ehrhart function
  \begin{equation}\label{primsimp_lem_eq1}
    \ehrh{\simpS}(t) =  \binom{\floor{t}+n}{n}
  \end{equation}
\end{lem}
\begin{proof}
  Equation \eqref{primsimp_lem_eq1} is well known for integer values of \(t\) (for instance see \cite[Sec.2.3]{beckRobinsDiscretely}).
  That \(\simpS\) is reduced follows from Lemma \ref{dilate_lem} and the observation that if \(\bv\) is chosen as in Equation \eqref{cross_eq1}, then \(\bv\) is primitive by Criterion \eqref{quillen-suslin}.
\end{proof}

We are now ready to introduce a generalization of primitive simplexes.
An integer radial \(k\)-simplex \(\simpS = \conv(\bzero, \lst{\ba}{1}{k})\) is called \emph{quasi-primitive} if \(\{\ba_2-\ba_1, \ldots, \ba_k-\ba_1\}\) is a primitive set.
The primitive simplex \(\conv\{\bzero, \ba_2-\ba_1, \ldots, \ba_k-\ba_1\}\) is a translation of the facet of \(\simpS\) opposite the origin.
Thus \(\simpS\) is quasi-primitive if an only if the facet opposite the origin is a translation of a primitive \((k-1)\)-simplex.
We will describe the Ehrhart functions of quasi-primitive simplexes in the following lemmas.

\newcommand{\dcone}{C}
\begin{lem}\label{cone_lem}
  Let \(\simpS = \conv(\bzero, \lst{\ba}{1}{n})\) be a quasi-primitive \(n\)-simplex with \(d = n!\vol(\simpS)\).
  Let \(A =[\lst{\ba}{1}{n}]\) and \(\Lambda = A \bbz^n\).
  Let
  \begin{equation*}
    \dcone = \cone(\lst{\ba}{1}{n}) \cap \Lambda = \{\alpha_1 \ba_1 + \ldots + \alpha_n \ba_n: \alpha_i \in \bbz_{\geq 0}, 1 \leq i \leq n\}.
  \end{equation*}
  Then there exist \(\lst{\bb}{1}{d} \in \cone(\lst{\ba}{1}{n}) \cap \bbz^n\) such that 
  \begin{equation*}
    \cone(\lst{\ba}{1}{n}) \cap \bbz^n = \{\lst{\bb}{1}{d}\} + \dcone.
  \end{equation*}
\end{lem}
\begin{proof}
  Let \(\bv\) be as in Equation \eqref{cross_eq1} chosen so that \(\bv \cdot \ba_1 \geq 0\) and thus so that \(\bv \cdot \ba_i = d\) for each \(\ba_i\).
  Let \(\ba_i' = (\ba_i - \ba_1)\) for \(2 \leq i \leq n\).
  Since \(\simpS\) is quasi-primitive, \(\{\lst{\ba'}{2}{n}\}\) is a primitive set and thus \(\bv\) is a primitive vector by Criterion \eqref{quillen-suslin}.

  Let 
  \begin{equation*}
    \simpS'(t) = \{\bx \in \cone\left(\lst{\ba}{1}{n}\right) \cap \bbz^n: \bv \cdot \bx = t\}.
  \end{equation*}
  Since \(\bv \cdot \ba_i = d\) for each \(1 \leq i \leq n\),
  \begin{equation*}
    \simpS'(t) = \conv\left(\lst{\frac{t}{d}\ba}{1}{n}\right) \cap \bbz^n.
  \end{equation*}
  By the proof of Lemma \ref{dilate_lem}, \(\bv \cdot \cone(\lst{\ba}{1}{n}) \subseteq \bbz_{\geq 0}\).
  As such \(\simpS'(t)\) is empty for non-integer values of \(t\) and 
  \begin{equation*}
    \cone(\lst{\ba}{1}{n}) \cap \bbz^n = \bigsqcup_{t=0}^\infty  \simpS'(t).
  \end{equation*}

  We will divide the remainder of this proof into several parts:

  \noindent\textit{Part 1:} Our first step is to show that for any integer \(t > 0\), if \(\bx, \by \in \simpS'(t)\), then 
  \begin{equation*}
    \by - \bx = \alpha_2 \ba'_2 + \ldots + \alpha_n\ba'_n,
  \end{equation*}
  where \(\lst{\alpha}{2}{n} \in \bbz\).
  
  Since \(\lst{\ba'}{2}{n}\) is a primitive set of \(n-1\) vectors with \(\ba_i' \cdot \bv = 0 \) for each \(i\), then \(\lst{\ba'}{2}{n}\) is basis for the rank \(n-1\) saturated sub-lattice \(\Lambda' = \{\bx \in \bbz^n: \bv \cdot \bx = 0\}\).
  Thus, \(\{\bx \in \bbz^n: \bv \cdot \bx = t\} = \Lambda' +t\bv\).
  As \(\bx, \by \in \Lambda' + t\bv\), there exist integers \(\lst{\alpha}{2}{n}\) such that \(\by - \bx = \alpha_2 \ba_2' + \ldots + \alpha_n \ba_n'\).

  \noindent \textit{Part 2: } Our next step is to show that if \(\bx, \by \in \simpS'(t)\) for some \(t> 0\) with \(\bx \neq \by\) then there exists \(\bz, \bw \in \simpS'(t-d)\).
  Where \(\bx = \bz + \ba_i\) and \(\by = \bw + \ba_j\) for some \(1 \leq i,j  \leq n\).
  As part of the proof we will also show that if \(t< d\) then \(\simpS'(t)\) contains at most one element.
  
  Since
  \begin{equation*}
    \simpS'(t) \subset \conv\left(\lst{\frac{t}{d}\ba}{1}{n}\right),
  \end{equation*}
  then \(\bx = x_1 \ba_1 + \ldots + x_n \ba_n\) and \(\by = y_1 \ba_1 + \ldots + y_n\ba_n\) for real numbers \(\lst{x}{1}{n}, \lst{y}{1}{n}\) where \(x_i,y_i \geq 0\) for each \(1 \leq i \leq n\) and \(\sum_{i=1}^n x_i = \sum_{i=1}^n y_i = \frac{t}{d}\).
  By part 1 \(\by - \bx = \alpha_2 \ba_2' + \ldots + \alpha_n \ba_n'\) where \(\lst{\alpha}{2}{n}\in \bbz\), thus
  \begin{align*}
    \by &= \bx +  \alpha_2 (\ba_2-\ba_1) + \ldots + \alpha_n (\ba_n-\ba_1)\\
    &= (x_1 -\sum_{i=2}^n \alpha_i) \ba_1 + (x_2+\alpha_2)\ba_2 + \ldots + (x_n+\alpha_n) \ba_n.
  \end{align*}
  Thus, \(y_1 = (x_1 -\sum_{i=2}^n \alpha_i) \) and \(y_i = x_i +\alpha_i\) for each \(2 \leq i \leq n\).
  Now let \(2\leq j \leq n\) be the smallest index for which \(\alpha_j \neq 0\).
  Suppose \(\alpha_j > 0\). 
  Then \(y_j - \alpha_j = x_i \geq 0\) and thus \(y_j -1 \geq 0.\) 
  Notice that \(\frac{t}{d}\) must be greater than \(1\) for this to occur as \(\frac{t}{d} = \sum_{i=1}^n y_i\) and each \(y_i \geq 0\).
  Likewise, if \(\alpha_j < 0\) then \(x_j - |\alpha_j| = y_j \geq 0\) and thus \(x_j - 1\geq 0\).
  Again this can only occur if \(\frac{t}{d}> 0\) which proves that \(\simpS'(t)\) has at most one element.
  We now must consider three cases:

  In the first case suppose that there exist \(1 \leq j, k \leq n\) so that \(\alpha_j>0\) and \(\alpha_k < 0\).
  Then let \(\bz = \bx - \ba_k = z_1\ba_1 + \ldots + z_n \ba_n\) and \(\bw = \by - \ba_j = y_1\ba_1 + \ldots + y_n \ba_n\) where \(z_k= x_k - 1\), \(z_i = x_i\) for \(i \neq k\), \(w_j = y_j -1\) and \(w_\ell = y_\ell\) for \(\ell \neq j\).
  By the above argument \(z_i, w_i \geq 0\) for each \(i\).
  Clearly \(\sum_{i=1}^n z_i= \sum_{i=1}^n w_i = \sum_{i=1}^n x_i -1 = \sum_{i=1}^n y_i - 1 = \frac{t-d}{d}\).
  Thus, \(\bz, \bw \in \conv(\lst{\frac{t-d}{d}\ba}{1}{n})\).
  Additionally, \(\bx, \by, \lst{\ba}{1}{n} \in \bbz^n\) thus \(\bw, \bz \in \bbz^n\).
  Then, \(\bw, \bz \in \conv(\lst{\frac{t-d}{d}\ba}{1}{n})\cap \bbz^n = \simpS'(t-d)\).

  In the second case suppose that there exists \(j\) so that \(\alpha_j > 0\) and that \(\alpha_i \geq 0\) for all \(i\). As in the first case take \(\bw= \by - \ba_j\).
  By the same argument as the first case \(\bw \in \simpS'(t-d)\).
  Let \(\bz = \bx - \ba_1 = z_1 \ba_1 + \ldots + z_n\ba_n\).
  Then \(x_1 = y_1 + \sum_{i=1}^n z_i \geq 0\).
  Since each \(\alpha_i \geq 0\) and \(\alpha_j > 0\) then \(x_1-1 > 0\).
  The argument to show that \(\bz \in \simpS'(t)\) is then the same as the first case.

  In the third case, there exists \(j\) so that \(\alpha_j<0\) and \(\alpha_i \leq 0\) for all \(i\). This case is the same as the second case except we take \(\bw= \by -\ba_1\) and \(\bz = \bx - \ba_j\). which completes part 2.

  \noindent\textit{Part 3:} 
  We next show that if
  \begin{equation*}
    \simpS_r = \{\bx \in \cone(\lst{\ba}{1}{n}) \cap \bbz: \bv \cdot \bx \equiv r \,(\text{mod }d)\}
  \end{equation*}
  so that 
  \begin{equation*}
    \cone(\lst{\ba}{1}{n})\cap \bbz^n = \bigsqcup_{r=0}^d \simpS_r.
  \end{equation*}
  Then \(\simpS_r = \bb_r + \dcone\) for some \(\bb_r\) with \(\bv \cdot \bb_r \cong r \,(\text {mod } d)\).
  
  An immediate consequence of part 2 is that if \(\simpS_r\) is non-empty then there exists a unique \(\bb_r \in \simpS_r\) that minimizes \(\bv \cdot \simpS_r\).
  A second immediate consequence of part 2 is that for any \(t \geq 0\), \(\simpS'(t+d) = \simpS'(t) + \{\lst{\ba}{1}{n}\}\).
  Combining these two proves part 3.

  \noindent\textit{Part 4:} To complete the proof we need to show that \(\simpS_r\) is non-empty for each \(0 \leq r \leq d\). 
  Recall from the proof Lemma \ref{dilate_lem} that the fundamental domain \(\setF = A[0,1)^n\) for lattice \(\Lambda\) is contained in \(\cone(\lst{\ba}{1}{n})\) and that \(\bv \cdot (\setF \cap \bbz^n)\) contains a complete set of residues mod \(d\).
  Thus the \(\simpS_r\) is non-empty for each \(r\) and thus by part 3 there exist \(\lst{\bb}{1}{d} \in \cone(\lst{\ba}{1}{n})\cap \bbz^n\) with \(\bv\cdot \bb_r \cong r \,(\text{mod }d)\) so that
  \begin{equation*}
    \cone(\lst{\ba}{1}{n}) \cap \bbz^n = \{\lst{\bb}{1}{d}\} + \dcone.
  \end{equation*}
\end{proof}

\newcommand{\tsimp}{\mathcal{T}}
\begin{lem}\label{ehr_quasi_lem}
  Let 
  \begin{equation*}
    \tsimp = \conv(\lst{\ba}{1}{k})
  \end{equation*}
  be a quasi-primitive \(n\)-simplex and let \(d = n! \vol(\tsimp)\).
  Then \(\simpS = \frac{1}{d} \tsimp\) is reduced and has Ehrhart function
  \begin{equation*}
    \ehrh{\simpS}(t) = \sum_{r=0}^{d-1} \binom{\floor{(t-r)/d} - \delta_r + n}{n}
  \end{equation*}
  where \(\delta_0 = 0\) and \(\delta_1, \ldots, \delta_{d-1}\) are non-negative integers.
\end{lem}
\begin{proof}
  Let \(\bv\) be as in Equation \eqref{cross_eq1} again chosen so that \(\bv \cdot \ba_1 > 0\).
  Then by Lemma \ref{dilate_lem},  \( \simpS\) is reduced.
  By Lemma \ref{cone_lem}
  \begin{equation}\label{ehr_quasi_lem_eq1}
    t\simpS \cap \bbz^n = \bigsqcup_{r=0}^n \left((\bb_r + \dcone)\cap \{\bx \in \bbr^n: \bv \cdot \bx \leq t\}\right).
  \end{equation}
  Observe that if \( \Lambda = A \bbz^n\) where \(A = [\lst{\ba}{1}{n}]\) then \(\tsimp\) is a primitive \(n\)-simplex in \(\Lambda\).
  Thus \(A^{-1} \tsimp\) is a primitive \(n\)-simplex in \(\bbz^n\) so by Lemma \ref{primsimp_lem}
  \begin{equation*}
    \#(\dcone \cap \{\bx \in \bbr^n: \bv \cdot \bx \leq t\}) = \#(t\tsimp \cap \Lambda) = \binom{\floor{t} -n}{n},
  \end{equation*}
  Then
  \begin{equation}\label{ehr_quasi_lem_eq2}
    \#(t\simpS \cap \Lambda) = \binom{\floor{t/d} -n}{n}.
  \end{equation}
  Since shifting by an integer lattice point does not change the number of lattice points in the interior of a polytope
  \begin{align*}
    \#((\bb_r+\dcone )\cap \{\bx \in \bbr^n: \bv \cdot \bx \leq t\}) &= \#(\dcone \cap \{\bx \in \bbr^n: \bv \cdot (\bx - \bb_r) \leq t\})
  \end{align*}
  for each \(0 \leq r \leq d\).
  Since \(\bv \cdot \bb_r \cong r \,(\text{mod }d)\) we can write \(\bv \cdot \bb_r = r + d\delta_r\) for some positive integer \(\delta_r\).
  Substituting in Equation \eqref{ehr_quasi_lem_eq2} we see that
  \begin{equation*}
    \#((\bb_r+\dcone )\cap \{\bx \in \bbr^n: \bv \cdot \bx \leq t\}) = \binom{\floor{(t-r)/d} + \delta_r - n}{n},
  \end{equation*}
\end{proof}

\textbf{Remark:} In general, the \(\delta_r\) values in Lemma \ref{ehr_quasi_lem} are not easy to find.
Consider the case where \(S = \{0, a_1e_1, \ldots, a_n e_n\}\) where \(\{\lst{a}{1}{n}\}\) is a pairwise co-prime set of integers.
Finding the \(\delta_r\) values is equivalent to finding the values of \(t\) for which there no solution to the equation
\begin{equation*}
  t = a_1 x_1 + \ldots + a_n x_n
\end{equation*}
where \(x_i\) is a non-negative integer for each \(1 \leq i \leq n\).
The values of \(t\) where there is no such solution are called the "gaps" of \((\lst{a}{1}{n})\).
Finding the largest such gap of \((\lst{a}{1}{n})\) is the Frobenius problem.
Solving the Frobenius problem is well known to be NP-hard \cite{ramirezFrobenius}.

\begin{lem}
  Let \(\tsimp\) be a quasi-primitive \(n\)-simplex.
  Then \(\tsimp\) is reduced if and only if it is primitive.
\end{lem}
\begin{proof}
  This follows directly from Lemma \ref{ehr_quasi_lem}.
  Let \(d = n! \vol(\tsimp)\).
   Then by Lemma \ref{ehr_quasi_lem}, \(\frac{1}{d}\tsimp\) is reduce and thus \(\tsimp\) is reduced if and only if \(d=1\).
  By Equation \eqref{simp_vol_eq} this occurs precisely when \(\tsimp\) is primitive.
\end{proof}

\section{Decomposition of polytopes into simplexes}\label{sec5}
Let \(\polyP \subset \bbr^n\) be a polytope with \(\vol(\polyP) >0\).
Let \(\lst{\simpS}{1}{k}\) be \(n\)-simplexes such that \(\polyP = \bigcup_{i=1}^k \simpS_i\) and for any \(1 \leq i,j \leq k\) with \(i \neq j\) then \(\simpS_i \cap \simpS_j\) is either empty or a common face of both \(\simpS_i\) and \(\simpS_j\).
Such a collection of simplexes is called a \emph{triangulation} of \(\polyP\).
It is well know, for instance see \cite{casselsGeometry}, that any polytope \(\polyP\) in \(\bbr^n\) has a triangulation.
Moreover, this triangulation can be chosen so that the vertices of each simplex are vertices of \(\polyP\).

In this paper we will need a few specific triangulations that are collected in the next three lemmas.
\begin{lem}\label{tri_lem1}
  Let \(V\) be a \(k\)-dimensional affine space with \(k<n\).
  Let \(\simpS_1'\) and \(\simpS_2'\) be \(k\)-simplexes in \(V\) with disjoint interiors.
  Let \(\bv \in \bbr^n\) with \(\bv \not \in V\).
  Then the \((k+1)\)-simplexes, \(\simpS_1 = \conv(\simpS_1', \bv)\) and \( \simpS_2 = \conv(\simpS_2', \bv)\) have disjoint interiors.
\end{lem}
\begin{proof}
  Suppose for the sake of contradiction that there exists \(\bu\) in the interior of both \(\simpS_1\) and \(\simpS_2\).
  Let \(L\) be the line that passes through \(\bv\) and \(\bu\)   (note that \(\bv \neq \bu\) since \(\bv\) is on the boundary of \(\simpS_1\) and \(\bu\) is in the interior).
  Since \(\bu\) is in the interior of \(\conv(\simpS'_1, \bv)\), \(\bu = x_1 \bv + (1-x_1) \bz_1\) for \(0 \leq x_1 \leq 1\) and some \(\bz_1\) in the interior of \(\simpS_1'\).
  Thus, \(L_1(x) = x \bv + (1-x) \bz_1\) is an equation for \(L\).
  Likewise, \(L_2(x) = x \bv + (1-x) \bz_2 \) is also an equation for \(L\).
  Notice that these equations indicate that \(L\) passes through both \(\bz_1\) and \(\bz_2\).
  However, \(L\) is not contained in \(V\) and thus can only intersect \(V\) in one point meaning \(\bz_1 = \bz_2\).
  This is a contradiction as \(\bz_1\) and \(\bz_2\) are assumed to be in the interiors of \(\simpS_1'\) and \(\simpS'_2\) respectively.
\end{proof}
\begin{lem}\label{tri_lem2}
  Let \(\polyP\) be a radially-convex polytope in \(\bbr^n\) with \(\vol (\polyP) > 0\).
  Then there exists a triangulation \(\lst{\simpS}{1}{k}\) of \(\polyP\) such that each \(\simpS_i\) has \(\bzero\) as one vertex and the remaining vertices of \(\simpS_i\) are vertices of \(\polyP\).
\end{lem}
\begin{proof}
  For each facet \(\setF\) of \(\polyP\) let \(A_\setF\) be the affine space containing \(\setF\).
  If \(A_\setF\) is not a subspace, i.e. \(\bzero \not \in A_\setF\) then we will call \(\setF\) an outer facet of \(\polyP\).
  For any \(\bx \in \polyP\) observe that the ray  \(r_{\bx} = \{t\bx: t \geq 0\}\) must intersect a facet of \(\polyP\) at some point, and in fact must intersect an outer facet since if \(A_{\setF}\) is a subspace then \(r_{\bx}\) is completely contained in \(A_{\setF}\).
  Thus if \(\overline{\polyP}\) is the union of the set of outer facets of \(\polyP\), then \(\polyP = \{\bx \in t \overline{\polyP}: 0 \leq t \leq 1\}\).
  Since each outer facet \(\setF\) is \((n-1)\)-dimensional polytope each \(\setF\) has a triangulation \(\setF = \bigcup_{i=1}^k \simpS_{i}'\) where each vertex of \(\simpS_i'\) is a vertex of \(\setF\).
  Then, by Lemma \ref{tri_lem1} \(\conv(\setF, \bzero) = \cup_{i=1}^n \conv(\simpS_i', \bzero)\) is a triangulation.
  Applying this result to each outer facet completes the proof.
\end{proof}
\begin{lem}\label{tri_lem3}
  Let \(\simpS = \conv(\lst{\ba}{0}{n})\) be a \(n\)-simplex and let \(\bu \in \simpS\).
  Let 
  \begin{equation*}
    \simpS_i' = \conv(\lst{\ba}{0}{i-1}, \lst{\ba}{i+1}{k})  
  \end{equation*}
  be the \(k+1\) facets of \(\simpS\) and let 
  \begin{equation*}
    \simpS_i = \conv(\simpS_i', \bu).
  \end{equation*}
  Then the \(\{\simpS_i: \bu \not \in \simpS'_i\}\) forms a triangulation of \(\simpS\). 
\end{lem}
\begin{proof}
  We can translate \(\simpS\) so that \(\bu = \bzero\).
  Then this lemma is a special case of Lemma \ref{tri_lem2}.
\end{proof}

Our next goal is to decompose radial simplexes into quasi-primitive simplexes which we do by examining a particular triangulation of a fundamental parallelepiped.
\newcommand{\simpmat}{\mathrm{simplex}}
For any full rank \(n \times k\) matrix \(C = [\lst{\bc}{1}{k}]\) let \[\simpmat(C) = \conv(\{\bzero, \lst{\bc}{1}{k}\}).\]

Let \(A = [\lst{\ba}{1}{n}]\), \(S = \simpmat(A)\) and \(\Lambda = A \bbz^n\).
Let 
\begin{equation}\label{e_matrix_eq1}
  E= [\be_1, \be_1 + \be_2, \ldots, \be_1 + \ldots + \be_n],
\end{equation}
so that
\begin{equation}\label{e_matrix_eq2}
  E^{-1} = [\be_1, \be_2 - \be_1, \be_3-\be_2, \ldots , \be_n-\be_{n-1}].
\end{equation}
Let \(B = A E^{-1} = [\lst{\bb}{1}{n}]\) so that \(\ba_i = \bb_1 + \cdots + \bb_i\) for each \(1 \leq i \leq n\) and so that \(\simpS = \simpmat(BE)\).
Observe that \(E, E^{-1} \in \gl_n(\bbz)\) and thus \(B\) is a basis matrix for \(\Lambda\).
\newcommand{\barF}{\overline{\setF}}
Let \( \setF = B[0,1)^n\) be the corresponding fundamental parallelepiped of \(\Lambda\) and \(\barF\) the closure of \(\setF\).
Let \([n] = \{1, \ldots, n\}\) and for each \(\mathcal{I} \subseteq [n]\) let \(\bb_\mathcal{I} = \sum_{i \in \mathcal{I}} \bb_i\).
Let
\begin{equation*}
  V = \{\bb_\mathcal{I}: \mathcal{I} \subseteq [n]\}
\end{equation*}
be the set of vertices of \(\barF\).
Notice that \(\ba_i = \bb_{\{1, \ldots, i\}} \in V\).
Now let \(s_n\) be the set of \(n\times n\) permutation matrices.
Then, for each \(\sigma \in s_n\), let \(\simpS_\sigma = \simpmat(B \sigma E)\).
Notice that for the identity matrix \(I\), \(\simpS_I = \simpS\).
It is not hard to see that the vertices of each \(\simpS_\sigma\) are a subset of \(V\).

The partial order on the power set of \([n]\) induces a partial order on \(V\) where \(\bb_{\mathcal{I}} \prec \bb_{\mathcal{J}}\) if and only if \(\mathcal{I} \subset \mathcal{J}\).
Hence
\begin{equation*}
  \simpS_\sigma = B\sigma E = \conv(\{\bzero,\lst{\bb}{\mathcal{I}_1}{\mathcal{I}_n}\}) 
\end{equation*}
where
\begin{equation*}
  \emptyset = \mathcal{I}_0 \subsetneq \mathcal{I}_1 \subsetneq \ldots \subsetneq \mathcal{I}_n = [n],
\end{equation*}
is a strictly increasing chain of length \(n+1\).

\begin{lem}\label{scaled_decomp_lem1}
  Let \(\barF\) and \(\simpS_\sigma\) be as above.
  Then 
  \begin{equation}\label{scaled_decomp_lem1_eq1}
    \barF = \bigcup_{\sigma \in s_n} \simpS_\sigma
  \end{equation}
  is a triangulation of \(\barF\)
\end{lem}
\begin{proof}
  We first prove Equation \eqref{scaled_decomp_lem1_eq1}.
  Let \(\bx \in \barF\), then \(\bx = x_1\ba_1 + \ldots + x_n \ba_n\) where \(0 \leq x_i \leq 1\) for each \(1 \leq i \leq n\).
  Let \(j_1, \ldots, j_n\) be an ordering of \([n]\) so that 
  \begin{equation}\label{scaled_simp_decomp_lem_eq2}
    0 \leq x_{j_1} \leq x_{j_2} \leq \ldots \leq x_{j_n} \leq 1.
  \end{equation}
  Then let \(y_1 = x_1\) and \(y_i = x_i - x_{i-1}\) for each \(2 \leq i \leq n\).
  Observe that by Equation \eqref{scaled_simp_decomp_lem_eq2} that \(y_{j_i} \geq 0\) for each \(i\) and that \(\sum_{i=1}^n y_{j_i} = x_{j_n} \leq 1\).
  Then 
  \begin{equation*}
    \bx = y_{j_1}\bb_{\{j_1\}} + y_{j_2}\bb_{\{j_1,j_2\}} + \ldots + y_{j_n}\bb_{\{\lst{j}{1}{n}\}}.
  \end{equation*}
  If \(\sigma\) is the permutation matrix that maps \(e_i\) to \(e_{j_i}\) for each \(1 \leq i \leq n\) then it is clear that \(\bx \in \simpS_\sigma\) which proves Equation \eqref{scaled_decomp_lem1_eq1}.

  To show that each \(\simpS_{\sigma_1}\) and \(\simpS_{\sigma_2}\) have disjoint interiors when \(\sigma_1 \neq \sigma_2\), observe that by Equation \eqref{simp_vol_eq}, \(\vol(\simpS_\sigma) = \frac{1}{n!} |\det(B\sigma E)| =  \frac{1}{n!}|\det(B)|\) for each \(\sigma \in s_n\).
  Since \(\vol(\barF) = |\det(B)|\) and there are \(n!\) elements of \(s_n\) then \(\vol(\simpS_{\sigma_1} \cap \simpS_{\sigma_2})\) must be zero.
  As such \(\simpS_{\sigma_1}\) and \(\simpS_{\sigma_2}\) must have disjoint interiors.

  Lastly,we can observe that \(\simpS_{\sigma_1} \cap \simpS_{\sigma_2}\) is a common face of each simplex by recalling that the vertices of both \(\simpS_{\sigma_1}\) and \(\simpS_{\sigma_2}\) are subsets of \(V\).
\end{proof}
  
\begin{lem}\label{scaled_simp_decomp_lem}
  Let \(\simpS = \conv(\bzero,\lst{\bb}{1}{n})\) be an \(n\)-simplex.
  Then for any positive integer \(t\), there exists a triangulation \(t \simpS = \bigcup_{i=1}^{t^n} \tsimp_i\).
  Where each \(\tsimp_i\) is of the form \(\bx + \simpS_\sigma\) for some \(\bx \in \spn_\bbz\{\lst{\ba}{1}{n}\}\) and \(\simpS_\sigma\) is as above.
  Thus, each \(\vol(\tsimp_i) = \vol(\simpS)\)  and if \(\simpS\) has rational/integer vertices so does each \(\tsimp_i\).
\end{lem}
\begin{proof}
  Let \(A = [\lst{\ba}{1}{n}]\) and \(\Lambda = A \bbz^n\).
  Let \(B = AE^{-1} = [\lst{\bb}{1}{n}] \) as above.
  Let \(\setF = A [0,1)^n\) and \(\barF\) be the closure of \(\setF\).
  As before \(\setF\) is a fundamental parallelepiped of \(\Lambda\) and thus \(\bbr^n = \Lambda + \setF\).
  In particular \(t\simpS\) is covered by a union of translates of \(\setF\) and thus also by a union of translates of \(\barF\).
  Thus, by Lemma \ref{scaled_decomp_lem1} there exist a set of simplexes \(\lst{\tsimp}{1}{\ell}\) where each \(\tsimp_i\) is of the form \(\bx + \simpS_\sigma\) for some \(\bx \in \Lambda\) and permutation matrix \(\sigma\), \(\tsimp_i \neq \tsimp_j\) for \(i \neq j\) and 
  \begin{equation*}
    t\simpS \subseteq \bigcup_{i=1}^\ell \tsimp_i.
  \end{equation*}
  Observe, that by Lemma \ref{scaled_decomp_lem1} the set of \(\tsimp_i\)'s have disjoint interiors and thus naturally form a triangulation of \(\bigcup_{i=1}^\ell \tsimp_i\)

  Now for each \(1 \leq k \leq n\), let
  \begin{equation*}
    \bv_k = \frac{\pm 1}{\det(\Lambda)} (\star(\wlst{\ba}{1}{k-1}\wedge\wlst{\ba}{k+1}{n})),
  \end{equation*}
  where the sign of \(\bv_k\) is chosen so that
  \begin{equation*}
    \bv_k \cdot \ba_k = 1.
  \end{equation*}
  Then, let
  \begin{equation*}
    H_k = \{\bz \in \bbr^n: \bv \cdot \bz \geq 1\}.
  \end{equation*}
  Additionally, let 
  \begin{equation*}
    \bv_0 = \frac{\pm1}{ \det(\Lambda)} \star((\ba_2-\ba_1)\wedge \ldots \wedge (\ba_n-\ba_1)),
  \end{equation*} 
  where the sign of \(\bv_0\) is chosen so that \(\bv \cdot \ba_i = 1 \) for each \(1 \leq k \leq n\). 
  Let 
  \begin{equation*}
    H_0 = \{\bz \in \bbr^n : \bz \cdot \bv_0 \leq t\}.
  \end{equation*}
  By construction each \(\bv_k\) is a normal vector for one the facets of \(t\simpS\) and 
  \begin{equation*}
    t\simpS = \bigcap_{k=0}^n H_k.
  \end{equation*}
  To show that \(t\simpS\) is exactly equal to \(\bigcup_{i=1}^j \tsimp_i\) we need to show that each \(\tsimp_i\) is a subset of \(H_k\) for each \(0 \leq k \leq n\).
  For \(H_0\) this is easy, \(\tsimp_i \subset t\barF\) and it is not hard to see that \(\barF \subset H_0\) since \(H_0\) is also the half space that corresponds the one of the facets of \(t\barF\).

  Observe that for any \(\bx = x_1 \ba_1 + \ldots x_n\ba_n \bn \in \Lambda\)
  \begin{equation*}
    \bv_k \cdot \bx =  x_1 \bv\cdot\ba_1 + \ldots x_n \bv\cdot \ba_n = x_k.
  \end{equation*}
  As such \(\bv \cdot \Lambda = \bbz\).
  In particular, if \(\ba_0\) is taken to be the zero vector,
  \begin{equation*}
    \bv_{k_1} \cdot \bb_{k_2} = \bv_{k_1} \cdot(\ba_{k_2}- \ba_{k_2-1}).
  \end{equation*}
  Then, 
  \begin{equation}\label{scaled_lem_eq1}
    \bv_{k_1} \cdot \bb_{k_2} = 
    \begin{cases}
      1 & \text{ if } k_2= k_1,\\
      -1 & \text{ if } k_2= k_1 -1,\\
      0 & \text{ otherwise}.
    \end{cases}
  \end{equation}
  let \(\sigma\) be the permutation matrix that maps \(\be_k\) to \(\be_{i_k}\) for \(1 \leq i \leq n\) so that the vertices of \(\simpS_\sigma\) are \(\bzero, \bb_{i_1}, \bb_{\{i_1,i_2\}}, \ldots, \bb_{\{\lst{i}{1}{n}\}}\).
  Then
  \begin{equation*}
    \bv_{k} \cdot \{\bzero, \bb_{i_1}, \bb_{\{i_1,i_2\}}, \ldots, \bb_{\{\lst{i}{1}{n}\}}\} = \{0,1\}
  \end{equation*}
  if \(k\) comes before \(k+1\) in the permutation given by \(\sigma\) and 
  \begin{equation*}
    \bv_{k} \cdot \{\bzero, \bb_{i_1}, \bb_{\{i_1,i_2\}}, \ldots, \bb_{\{\lst{i}{1}{n}\}}\} = \{-1,0\}
  \end{equation*}
  if \(k\) comes after \(k+1\).
  Thus, since \(\simpS_\sigma\) is the convex hull of its vertices, \(\bv \cdot \simpS_{\sigma}\) is equal to either the interval \([0,1]\) or \([-1,0]\) depending on \(\sigma\).
  In either case for each \(\bx \in \Lambda\) and \(\sigma \in s_n\), 
  \begin{equation*}
    \bv_k \cdot(\bx + \simpS_\sigma) = [\alpha, \alpha +1]
  \end{equation*}
  for some integer \(\alpha\).

  By construction,  \(\tsimp_{i} \subset H_{k}\) if and only \(\bv_{k} \cdot \tsimp_{i} = [\alpha, \alpha + 1]\) where \(\alpha +1 \leq t\).
  Now for each \(\tsimp_i\) there exists a point \(\by_i\) in the interior of \(\tsimp_i \cap t\simpS\) by our prior assumptions.
  Since \(\by_i\) is in the interior of \(\simpS\), \(0 < \bv_k \cdot \by < t\) for each \(1 \leq k \leq n\).
  Since \(\tsimp_i = \bx_i + \simpS_\sigma\) for some \(\bx_i \in \Lambda\) and \(\sigma \in s_n\) then \(\bv_k \cdot \tsimp_i = [\floor{\bv_k \cdot \by}, \floor{\bv_k \cdot \by}+1]\).
  Since \(\by_i\) is an interior point of \(\tsimp_i\), \(\bv_k \cdot \by_i\) is not an integer.
  Thus, \(\floor{\bv_k \cdot \by} < \bv_k \cdot \by <  \floor{\bv_k \cdot \by}+1 \leq t\).
  Then, \(\tsimp_i \subset H_k\) for each \(1 \leq k \leq n\) and thus \(t\simpS = \bigcup_{i=1}^j \tsimp_i\).

  Lastly, to show that \(j = t^n\), observe that since the set of \(\tsimp_i\)'s form a triangulation of \(t\simpS\),
  \begin{equation*}
    t^n \vol(\simpS) = \vol(t\simpS) = \sum_{i=1}^j \tsimp_i = j \vol(\simpS),
  \end{equation*}
  which completes the proof.
\end{proof}

The final two lemmas of this section allow us to decompose radial integer simplexes into quasi-primitive simplexes.

\begin{lem}\label{prim_decomp_lem}
  Let \(\simpS = \conv(\lst{\ba}{0}{n})\) be an integer \(n\)-simplex.
  Then, there exists a positive integer \(\alpha\) so that \(\alpha \simpS\) has a triangulation
  \begin{equation*}
    \alpha \simpS = \bigcup_{i=1}^{k} \tsimp_i
  \end{equation*}
  for some \(k \geq 1\) such that each \(\tsimp_i = \tsimp_i' + \bx\) where \(\tsimp_i'\) is a primitive simplex and \(\bx \in \bbz^n\).
\end{lem}
\begin{proof}
  Since \(\simpS\) is an integer \(n\)-simplex \(\vol(\simpS) = \frac{d}{n!}\) for some positive integer \(d\) by Equation \eqref{simp_vol_eq}.
  To prove this lemma we will show there is a positive integer \(\alpha'\) so that there is a triangulation of \(\alpha'\simpS = \cup_{i=1}^j \mathcal{U}_i\) where each \(\vol(\mathcal{U}_i) < \frac{d}{n!}\).
  We can then repeatedly apply the result until \(\alpha \simpS\) is decomposed into integer simplexes with volume \(\frac{1}{n!}\).
  Then any integer simplex with volume \(\frac{1}{n!}\) is a translate of a primitive simplex again by Equation \eqref{simp_vol_eq}.

  Since shifting by an integer lattice point does not  change the number/arrangement of integer points in \(\simpS\) we can assume without loss of generality that \(\ba_0 = \bzero\).

  Let \(A = [\lst{\ba}{1}{n}]\).
  If \(\gcd(A) = g > 1\) we can triangulate \(\simpS\) into \(g^n\) simplexes each with volume \(\frac{\vol(\simpS)}{g^n}\) by Lemma \ref{scaled_simp_decomp_lem}.
  As such, we can assume without loss of generality that \(\gcd(A) = 1\).
 If \(|\det(A)| = 1\) then \(\simpS\) is primitive and we are done, so assume that \(|\det(A)| > 1\).

  Consider the lattice \(\Lambda = A \bbz^n\).
  Since \(A\) is a full-rank integer matrix with \(|\det(A)| > 1\), \(\Lambda\) is a full-rank proper sub-lattice of \(\bbz^n.\)
  Let \(\setF = A [0,1)^n\) be a fundamental parallelepiped.
  As in the proof of Lemma \ref{dilate_lem}, \(\setF \subset \cone(\{ \lst{\ba}{1}{n}\})\) and since \(\Lambda\) is proper sub-lattice of \(\bbz^n\), there exists a point \( \bx \in \setF \cap \bbz^n\) with \(\bx \not\in \Lambda\).
  Let \(\beta\) be the smallest integer such that \( \bx \in \beta \simpS\).
  Then \(\bx = x_1 \ba_1 + \ldots + x_n \ba_n\) where each \(0 \leq x_i \leq 1\) and \( \sum_{i=1}^n x_i \leq \beta\).
  Let \(x_0 = \beta - \sum_{i=1}^n x_i\).
  Since \(\beta\) was chosen to be the smallest value for which \(\bx \in \beta \simpS\), \(0 \leq x_0\leq 1\).
  
  Let 
  \begin{equation*}
    \tsimp_0 = \conv \{\bx, \lst{\beta \ba}{1}{n}\}
  \end{equation*}
  and 
  \begin{equation*}
    \tsimp_i = \conv \{\bzero, \lst{\beta\ba}{1}{i-1}, \bx, \lst{\beta\ba}{i+1}{n}\}
  \end{equation*}
  for \(1 \leq i \leq n\).

  By Lemma \ref{tri_lem3} the set of non-generate \(\simpS_i\)'s is a triangulation of \(\beta \simpS\).
  Then
  \begin{align*}
    n! \vol(\tsimp_i) &= \det[\lst{\beta\ba}{1}{i-1}, \bx, \lst{\beta\ba}{i+1}{n}] \\
    &= \det[\lst{\beta\ba}{1}{i-1}, x_i \ba, \lst{\beta\ba}{i+1}{n}] \\
    &= x_i \beta^{n-1} n! \vol(\simpS),
  \end{align*}
  for each \( 1 \leq i \leq n\).
  Observe that since \(\lst{\tsimp}{0}{n}\) forms a triangulation of \( \beta \simpS\) and thus
  \begin{equation*}
    \vol(\beta \simpS) = \sum_{i=0}^n \vol(\tsimp_i)
  \end{equation*}
  and thus
  \begin{equation*}
    \vol(\tsimp_0) = (\beta - \sum_{i=1}^n x_i )\beta^{n-1} \vol(\simpS) = x_0 \beta^{n-1} \vol(\simpS).
  \end{equation*}
  Now let
  \begin{equation*}
    \tsimp_i' = \conv(\lst{\beta \ba}{0}{i-1}, \lst{\beta \ba}{i+1}{n}) = \beta\conv(\lst{\ba}{0}{i-1}, \lst{\ba}{i+1}{n})
  \end{equation*}
  so that \(\tsimp_i = \conv(\tsimp, \bx)\).
  Each \(\tsimp_i'\) is equal to \(\beta\) times an integer simplex.
  Thus each \(\tsimp_i'\) has triangulation
  \begin{equation*}
    \tsimp_i' = \sum_{j=1}^{\beta^{n-1}} \tsimp'_{ij}
  \end{equation*}
  by Lemma \ref{scaled_decomp_lem1}, where each \(\tsimp'_{ij}\) is an integer \(n-1\) simplex with \(\vol_{n-1} (\tsimp'_{ij}) = \frac{1}{\beta^{n-1}}\vol_{n-1}(\tsimp'_i)\).
  Now let \(\tsimp_{ij} = \conv(\tsimp'_{ij}, \conv)\).
  Then, by Lemma \ref{tri_lem2},
  \begin{equation*}
    \tsimp_i = \bigcup_{j=1}^{\beta^{n-1}} \tsimp_{ij}
  \end{equation*}
  is a triangulation of \(\tsimp_i\) where each \(\tsimp_{ij}\) is an integer simplex with \(\vol(\tsimp_{ij}) = \frac{1}{\beta^{n-1}}\vol(\tsimp_i) = x_i \vol(\simpS)\) (assuming \(x_i \neq 0\), i.e. \(\tsimp_i\) is non-degenerate).
  Since \(\beta\simpS\) triangulates into the set of the \(\tsimp_i\)'s, the set \(\{\tsimp_{ij}: x_i \neq 0\}\)
  is a triangulation of \(\simpS\).
  Since each \(x_i < 1\), \(\beta\simpS\) has a triangulation into integer simplexes with volume less than \(\vol(\simpS)\) which is sufficient to complete the proof by the above discussion.
\end{proof}

Lemma \ref{prim_decomp_lem} allows us to decompose simplexes into shifted primitive simplexes.
However, in order to relate the \(\ehrh{\polyP}\) and \(\rcount{\polyP}\) functions we will specifically need radial simplexes.
The next lemma allows us to do so at the expense of using quasi-primitive simplexes instead of primitive simplexes.

\begin{lem}\label{quasi-decomp}
  Let \(\simpS= \conv(\bzero, \lst{\ba}{1}{n})\) be a radial integer \(n\)-simplex.
  Then there exists integer \( \alpha\) so that 
  \begin{equation*}
      \alpha \simpS = \bigcup_{i_1}^k \tsimp_i
  \end{equation*}
  is a triangulation where each \(\tsimp_i\) is a quasi-primitive simplex.
\end{lem}
\begin{proof}
  Let \(\simpS' = \conv(\lst{\ba}{1}{n})\).
  By Lemma \ref{prim_decomp_lem} there exists a positive integer \(\alpha\) so that
  \begin{equation*}
      \alpha \simpS' = \bigcup_{i=1}^k \tsimp_i'
  \end{equation*}
  is triangulation where each \(\tsimp_i'\) is a shifted primitive simplex.
  Let \(\tsimp_i = \{\conv(\tsimp_i', \bzero): 1 \leq i \leq k\}\) for each \(i\).
  By construction each \(\tsimp_i\) is a quasi-primitive simplex.
  By Lemma \ref{tri_lem2}
  \[
    \alpha \simpS = \bigcup_{i=1}^k \tsimp_i
  \]
  is a triangulation of \(\alpha \simpS\) into quasi-primitive simplexes.
\end{proof}

These triangulations allow us to apply the results of Section \ref{simp_section} to more general classes of polytopes.
The first such class is the class of radially convex polytopes that have a triangulation into primitive simplex.
We call such polytopes \emph{primitive polytopes}.
Since they can be triangulated into reduced simplexes, primitive polytopes are reduced. 

\section{Proof of theorems \ref{main1} and \ref{main2}}\label{sec6}
We will first need the following technical lemma:

\begin{lem}\label{zeta_lem}
  Let \(t \geq 1\), then
  \begin{align}
    -(t+1)(1+\ln t) \leq \sum_{\ell=1}^t \mu(t) \floor{\frac{t}{\ell}} &\leq 1 + t\ln t,
  \end{align}
  and for \(n \geq 2\),
  \begin{align}
    \sum_{\ell=1}^t \mu(\ell) \floor{\frac{t}{\ell}}^n &\leq \frac{t^n}{\zeta(n)} + (n-1)t\\
    \sum_{\ell=1}^t \mu(\ell) \floor{\frac{t}{\ell}}^n &\geq \sum_{k=0}^{n-2}\binom{n}{k}\frac{(-1)^k(t+1)^{n-k}}{\zeta(n-k)}-n2^{n-1} - n(1 +\ln t) -t.
  \end{align}
\end{lem}
\begin{proof}
  The proof of this lemma is largely the same as the proof of Theorem 330 of \cite{hardyWrightNumbers}, except we bound \(\floor{\frac{t}{\ell}}\) with 
  \begin{equation*}
      \frac{t-\ell+1}{\ell} \leq \left\lceil \frac{t-\ell+1}{\ell} \right \rceil = \floor{\frac{t}{\ell}} \leq \frac{t}{\ell}.
  \end{equation*}
  For the sake of brevity the proof is omitted here.
  The full proof can be found in Appendix \ref{append}
\end{proof}

We are now ready to bound \(\rcount{\polyP}\) beginning with the case when \(\polyP\) is primitive.

\begin{proof}[Proof of Theorem \ref{main2}]
  Since \(\polyP\) is primitive it is reduced and thus by Lemma \ref{mobius_lem}
  \begin{equation*}
    \rcount{\polyP}(t) = \sum_{\ell=1}^t \mu(\ell) (\ehrh{\polyP}(\floor{t/\ell})-1) = \sum_{\ell=1}^t \mu(\ell) \sum_{k=0}^n a_k \floor{t/\ell}^n - \sum_{\ell=1}^t \mu(\ell)
  \end{equation*}
  The result then follows from Lemma \ref{zeta_lem} and by bounding \(-t \leq \sum{\ell=1}^n \mu(\ell) \leq t\).
\end{proof}

We will next prove a special case of Theorem \ref{main1} for quasi-primitive simplexes.

\begin{lem}
  Let \(\tsimp\subset \bbr^n\) be a quasi-primitive \(n\)-simplex with volume \(\frac{d}{n!}\). Then
  \begin{equation*}
    \rcount{\tsimp}(t) = \frac{d}{n!\zeta(n)}t^n + \bigo(t^{n-1}) + \bigo(t \ln t).
  \end{equation*}
\end{lem}
\begin{proof}
  By Lemma \ref{ehr_quasi_lem}, \(\simpS\) is reduced with
  \begin{align*}
    \ehrh{\simpS}(t) &= \sum_{r=0}^{d-1} \binom{\floor{(t-r)/d}-\delta_r + n}{n} = \sum_{r=0}^{d-1} \left(\frac{\floor{t/d}^n}{n!} + \bigo(\floor{t/d}^{n-1})\right)\\
    &= d\frac{\floor{t/d}^n}{n!} + \bigo(\floor{t/d}^{n-1})
  \end{align*}
  thus by Equation \eqref{ehr_scale}
  \begin{equation}
    \ehrh{\tsimp}(t) = d\frac{\floor{t}^n}{n!} + \bigo(\floor{t}^{n-1}).
  \end{equation}
  By Lemma \ref{mobius_lem}
  \begin{equation*}
    \rcount{\tsimp}(t) = \sum_{\ell=1}^{t} \mu(\ell)\left(d\frac{\floor{t/\ell}^n}{n!} + \bigo(\floor{t/\ell}^{n-1})\right),
  \end{equation*}
  and thus the result follows from Lemma \ref{zeta_lem}.
\end{proof}

\begin{lem}\label{rcount-union-lem}
  Let \(\polyP_1\) and \(\polyP_2\) be rational polytopes with disjoint interiors.
  Then 
  \begin{equation*}
    \rcount{\polyP_1 \cup \polyP_2}(t) = \rcount{\polyP_1}(t)+\rcount{\polyP_2}(t) + \bigo(t^{n-1})
  \end{equation*}
\end{lem}
\begin{proof}
  Since \(\polyP_1\) and \(\polyP_2\) have disjoint interiors \(\polyP_1 \cap \polyP_2\) is contained in the union of the boundaries of \(\polyP_1\) and \( \polyP_2\).
  Thus \(\polyP_1 \cap \polyP_2\) is contained in a union of \(n-1\) dimensional polytopes.
  As an \(n-1\) dimensional polytope contains at most \(\bigo(t^{n-1})\), lattice points, \(\polyP_1 \cap \polyP_2\) contains at most \(\bigo(t^{n-1})\) lattice points.
  Since primitive points are lattice points \(\polyP_1 \cap \polyP_2\) contains at most \(\bigo(t^{n-1})\) primitive points.
  Thus 
  \begin{equation*}
    \rcount{\polyP_1 \cup \polyP_2}(t) = \rcount{\polyP_1}(t)+\rcount{\polyP_2}(t) - \rcount{\polyP_1 \cap \polyP_2}(t) = \rcount{\polyP_1}(t)+\rcount{\polyP_2}(t) + \bigo(t^{n-1})
  \end{equation*}
\end{proof}

We are now ready to prove Theorem \ref{main1}, beginning with the special case of quasi-primitive simplexes.

\begin{lem}\label{rcound-quasi-lem}
    Let \(\simpS\) be a quasi-primitive \(n\)-simplex in \(\bbr^n\) with \(\vol(\simpS) = \frac{d}{n!}\) with \(n \geq 2\).
    Then
    \begin{equation*}
      \rcount{\simpS}(t) = \frac{d}{n!\zeta(n)}t^n + \bigo(t^{n-1}) + \bigo(t \ln t).
    \end{equation*}
\end{lem}
\begin{proof}
  Let \(\tsimp = \frac{1}{d}\simpS\).
  Then by Lemma \ref{ehr_quasi_lem}, \(\tsimp\) is reduced with
  \begin{equation*}
    \ehrh{\tsimp}(t) = \sum_{r=0}^{d-1} \binom{\floor{(t-r)/d} - \delta_r + k}{k}
  \end{equation*}
  for some \(\delta_0, \ldots, \delta_{d-1} \in \bbz\).
  Thus
  \begin{equation*}
    \ehrh{\tsimp}(t) = \frac{d}{n!}\floor{\frac{t}{d}}^n + \bigo(t^{n-1}) + \bigo(t \ln t).
  \end{equation*}
  Since \(\tsimp\) is reduced, by Lemma \ref{mobius_lem}
  \begin{equation*}
    \rcount{\tsimp}(t) =  \frac{d}{n!}\sum_{\ell=1}^t \mu(\ell) \floor{\frac{t/d}{\ell}}^n + \bigo(t^{n-1}),
  \end{equation*}
  which by Lemma \ref{zeta_lem},
  \begin{equation*}
    \rcount{\tsimp}(t) = \frac{1}{n!\zeta(n)}(t/d)^n + \bigo(t^{n-1}) + \bigo(t \ln t).
  \end{equation*}
  Thus
  \begin{equation*}
      \rcount{\simpS}(t) = \rcount{d\tsimp}(t) = \frac{1}{n!\zeta(n)}(t)^n + \bigo(t^{n-1}) + \bigo(t \ln t).
  \end{equation*}
\end{proof}

\begin{proof}[Proof of Theorem \ref{main1}]
  Our goal is to prove Equation \eqref{main1_eq} for an arbitrary polytope with rational vertices and non-zero volume. 
  We have already proven Equation \eqref{main1_eq} for primitive and quasi-primitive simplexes in Theorem \ref{main3} and Lemma \ref{rcound-quasi-lem} respectively.

  Our next step is prove Equation \eqref{main1_eq} for an arbitrary radial \(n\)-simplex \(\simpS\) with rational vertices. 
  By Lemma \ref{quasi-decomp}, \(\simpS\) has a triangulation into \(a_1\tsimp_1, \ldots, a_j\tsimp_j\) for some \(j\), where \(\lst{a}{1}{j}\in \bbq\) and each \(\tsimp_i\) is a quasi-primitive simplex.
  By Lemma \ref{rcount-union-lem}
  \begin{equation*}
      \rcount{\simpS}(t) = \sum_{i=1}^j \rcount{a_i\tsimp_i}(t) + \bigo(t^{n-1}) = \frac{t^n}{\zeta(n)}\sum_{i=1}^j \vol(a_i\tsimp_i) + \bigo(t^{n-1}) + \bigo(t \ln t)
  \end{equation*}
  Since \(a_1\tsimp_1, \ldots, a_j\tsimp_j\) is a triangulation of \(\simpS\)
  \begin{equation*}
    \vol(\simpS) = \sum_{i=1}^j \vol(a_i \tsimp_i),
  \end{equation*}
  which proves the theorem for rational radial simplexes.

  Next, we prove Equation \eqref{main1_eq} for an arbitrary radially convex polytope \(\polyP\) with rational vertices.
  By Lemma \ref{tri_lem2} there is triangulation of \(\polyP\) into \(\simpS_1, \ldots, \simpS\) where \(\simpS_i\) is a radial \(n\)-simplex for each \(1\leq i \leq j\).
  Since the non-zero vertices of \(\simpS_i\) are a subset of the vertices of \(\polyP\), \(\simpS_i\) is a rational simplex for each \(i\).
  Again, by Lemma \ref{rcount-union-lem}
  \begin{equation*}
    \rcount{\polyP}(t) = \sum_{i=1}^j \rcount{\simpS_i}(t) + \bigo(t^{n-1}).
  \end{equation*}
  By the previous part,
  \begin{equation*}
    \rcount{\polyP}(t) = \frac{t^n}{\zeta(n)}\sum_{i=1}^j \vol(\simpS_i) + \bigo(t^{n-1}) + \bigo(t\ln t),
  \end{equation*}
  which proves the theorem for radially convex rational polytopes.

  We can now prove the theorem for an arbitrary convex polytope \(\polyP\) with rational vertices.
  If \(\bzero \in \polyP\) then \(\polyP\) is radially convex and we are done by the previous part.
  Thus, suppose \(\bzero \not \in \polyP\).
  \newcommand{\polyQ}{\mathcal{Q}}
  Let \(\polyQ = \conv(\bzero, \polyP)\) and let \(\polyP'\) be the closure of \(\polyQ \setminus \polyP\).
  Observe both \(\polyQ\) and \(\polyP'\) are radially convex by construction and have rational vertices since \(\polyP\) has rational vertices.
  Moreover, \(\polyP'\) and \(\polyP\) have disjoint interiors.
  Thus by Lemma \ref{rcount-union-lem},
  \begin{equation*}
      \rcount{\polyP}(t) = \rcount{\polyQ}(t) - \rcount{\polyP'}(t) = \frac{\vol(\polyP)}{\zeta(n)}t^n + \bigo(t^{n-1}) + \bigo(t\ln t).
  \end{equation*}

  Finally, we complete the proof by proving the theorem for an arbitrary polytope \(\polyP\) with rational vertices.
  Since \(\polyP\) is a polytope there is a triangulation of \(\polyP\) into (n)-simplexes \(\simpS_1, \ldots, \simpS_j\) for some \(j \geq 0\).
  Since any simplex is convex polytope
  \begin{equation*}
    \rcount{\simpS_i}(t) = \frac{\vol(\simpS_i)}{\zeta(n)}t^n + \bigo(t^{n-1}) + \bigo(t\ln t),
  \end{equation*}
  for each \(1 \leq i \leq j\).
  Thus by Lemma \ref{rcount-union-lem},
  \begin{equation*}
    \rcount{\polyP} = \sum_{i=1}^j \frac{\vol(\simpS_i)}{\zeta(n)}t^n + \bigo(t^{n-1}) + \bigo(t\ln t) = \frac{\vol(\polyP)}{\zeta(n)}t^n + \bigo(t^{n-1}) + \bigo(t\ln t).
\end{equation*}
\end{proof}
\section{Proof of Theorem \ref{main3}}\label{sec7}

Throughout this section \(S = \{\lst{\ba}{1}{k}\} \subset \bbz^n\) be a fixed primitive set with \(k < n-1\).
Let \( \lst{\bb}{k+1}{n}\) be any collection of vectors such that \(\lst{\ba}{1}{k}, \lst{\bb}{k+1}{n}\) is a basis for \(\bbz^n\).
Let \(A =[\lst{\ba}{1}{k}]\) and \(B=[\lst{\bb}{k+1}{n}]\).
Then let \(\Lambda = A \bbz^k\) and \(\Omega = B \bbz^{n-k}\) so that 
\begin{align*}
  \bbz^n = \Lambda \oplus \Omega.
\end{align*}
Finally, let \(V = \spn_\bbr \Lambda\) and \(U = \spn_\bbr \Omega\).

Now let \(\polyP \subset \bbr^n\) be a convex polytope with rational vertices and let \(\polyP_V\) be the projection of \(\cP\) onto \(V\) and \(\cP_U\) to be the projection of \(\polyP\) onto \(U\).
For any \(\bx \in V\) define 
\begin{equation*}
  \polyP_{U, \bx} = \cP \cap \left(U + \bx\right).
\end{equation*}
Observe that since \(\bbz^n = \Lambda \oplus \Omega\), for any \(\bz \in \cP \cap \bbz^n\), there exists some \(\bx \in \Lambda\) so that \(\by \in \cP_{U, \bx} \cap \Lambda\).
Thus 
\begin{equation}\label{polyslice}
  \ehrh{\polyP}(t) = \sum_{\bx \in t\cP_V \cap \Lambda} \ehrh{\polyP_{U,\bx}}'(t),
\end{equation}
where 
\begin{equation*}
  \ehrh{\polyP_{U,\bx}}'(t) = \#\{\bx \in t(\polyP_{U,\bx} - \bx) \cap \Omega\}.
\end{equation*}
It is important to note that \(U\) is a rational subspace (in the sense that it may be spanned by a basis of rational vectors).
Since \(U\) is a rational subspace and \(\polyP_{U,\bx}-\bx\) has rational vertices, \(\polyP_{U,\bx}-\bx\) is a polytope with rational vertices provided that \(\polyP_{U,\bx}-\bx\) is non-empty.

Consider the mapping given by the the matrix \((B^TB)^{-1}B^T\).
Clearly, 
\begin{equation*}
  (B^TB)^{-1}B^T \Lambda  = (B^TB)^{-1}B^T B \bbz^{n-k} = \bbz^{n-k}.
\end{equation*}
Thus
\begin{equation*}
  \ehrh{\polyP_{U,\bx}}'(t) = \{\bx \in t(B^TB)^{-1}B^T(\polyP_{U,\bx} - \bx) \cap \bbz^{n-k}\},
\end{equation*}
which is precisely the definition of \(\ehrh{(B^TB)^{-1}B^T(\polyP_{U, \bx} - \bx)}(t)\).
As such, \(\ehrh{\polyP_{U,\bx}}'(t)\) is the Ehrhart function of a polytope in \(\bbr^{n-k}\).
Moreover, if \(\bx\) is a rational vector then \((B^TB)^{-1}B^T(\polyP_{u,\bx} - \bx)\) has rational vertices since \((B^TB)^{-1}B^T\) is a rational matrix.
It will be important to note that since \(\polyP_{U,\bx} - \bx\) is contained entirely in \(U\).
Then
\begin{equation}\label{slice_vol_eq}
  \vol_{U}(\polyP_{U,\bx} - \bx) = \frac{\vol_U(\polyP_{U,\bx} - \bx)}{|\det((B^TB)^{-1})|} = \frac{\vol_U(\polyP_{U,\bx} - \bx)}{\|\wlst{\bb}{k+1}{n}\|} = \frac{\vol_U(\polyP_{U,\bx} - \bx)}{\det(\Omega)}.
\end{equation}

There is one final lemma we will need to prove Theorem \ref{main3}.
\begin{lem}\label{riemann}
  With the above notation
  \begin{equation*}
      \sum_{\bx \in t\polyP_V \cap \Omega} \vol_{U} (t(\polyP_{U,\bx}-\bx)) = \det(\Omega)\vol (\polyP) t^n + \bigo(t^{n-k}).
  \end{equation*}
\end{lem}
\begin{proof}
  Since \(\polyP\) is a convex polytope, it is not hard to see that \(f(\bx)\) is a continuous piecewise linear function of \(\bx\) on \(\inter(\polyP_V)\).
  Thus, \(f(\bx)\) is a Lipschitz continuous function.
  Remark: \(f(x)\) may not be defined on \(\partial \polyP_V\), this occurs when one of the facets of \(\polyP\) is parallel to \(V\).
  Since shifting \((t\polyP)_{U,\bx}-\bx\) by a constant vector will not change the volume,
  \begin{equation*}
    \frac{1}{t^n} \sum_{\bx \in t\polyP_V \cap \Lambda} \vol_{U} ((t\cP)_{U,\bx}-\bx) = \frac{1}{t^n} \sum_{\bx \in t\polyP_V \cap \Omega^\perp} \vol_{U} ((t\polyP)_{U,\bx}-\bx)
  \end{equation*}
  where \(\Omega^\perp = \text{proj}_{U^\perp} \Lambda\).
  Observe that this is a Riemann sum approximation of the integral
  \begin{equation*}
      \frac{1}{\det(\Omega^\perp)}\int_{\bx \in \polyP_{V^\perp}} \vol_{U}( \polyP_{U,\bx}-\bx) d\bx = \frac{\vol(\polyP)}{\det(\Omega^\perp)}.
  \end{equation*}
  Since \(\bbz^n = \Lambda \oplus \Omega\), \(\det(\Omega^\perp)^{-1} = \det(\Omega)\).
  Thus if \(C_{V,U}\) is the Lipschitz constant of \(f(\bx)\), then by Theorem 5.5 and Example 1.1 of \cite[Chapter 2]{kuiperNiederreiter}
  \begin{equation*}
     \left|\frac{1}{t^n} \sum_{\bx \in t\polyP_V \cap \Lambda} \vol_{U} ((t\cP)_{U,\bx}-\bx) - \vol(\polyP) \det (\Omega)\right| \leq\frac{ C_{V,U}^n}{t^{k}}.
  \end{equation*}
  Multiplying both sides of the equation by \(t^n\) then completes the proof.
\end{proof}

We are now ready to consider the number of ways to extent \(\{\lst{\ba}{1}{k}\}\) to a primitive set of \(k+1\) lattice points.
Let 
\newcommand{\cZ}{\mathcal{Z}}
\begin{equation*}
  \cZ_S = \{\bz \in \bbz^n: S \cup \{\bz\} \text{ is primitive}\}.
\end{equation*}
Suppose \(\bz = z_1 \ba_1 + \ldots +z_k \ba + z_{k+1}\bb_{k+1}+ \ldots + z_n \bb_n \in \cZ_S\).
By Criterion \ref{quillen-suslin}
\begin{equation}\label{sec7_eq1}
  1 = \gcd(\wlst{\ba}{1}{k} \wedge \bz) = \gcd(\wlst{\ba}{1}{k} \wedge (z_{k+1}\bb_{k+1}+ \ldots + z_n\bb_n)),
\end{equation}
by the square-free property of the wedge product.
By Lemma \ref{prim_pres}, Equation \eqref{sec7_eq1} is satisfied if and only if \(\gcd(\lst{z}{k+1}{n}) = 1\).
As such 
\begin{equation*}
  \cZ_S = \Lambda \oplus B(\prim(\bbz^{n-k})).
\end{equation*}
By Equation \eqref{prim_des},
\begin{equation}\label{prim_cross_eq}
  \cZ_S = \Lambda \oplus B \left(\bbz^{n-k}\setminus \bigcup_{d=2}^\infty d \bbz_{n-k}\right) = \Lambda \oplus \left(\Omega \setminus \bigcup_{d=2}^\infty d\Omega \right).
\end{equation}

We are now ready to prove Theorem \ref{main3}:
\begin{proof}[Proof of Theorem \ref{main3}]
  We will start with the case that \(\polyP\) is convex polytope with rational vertices and non-zero volume.
  Using the same notation as above, let 
  \begin{equation*}
    \rcount{\polyP, \bx}^\Omega(t) = \#\{\bz \in (tP)_{V,\bx}: S \cap \{\bz\} \text{ is primitive}\}.
  \end{equation*}
  By Equation \eqref{prim_cross_eq},
  \begin{equation*}
    \rcount{\polyP, \bx}^\Omega(t) = \rcount{(B^TB)^{-1}B^T(\polyP_{U, \bx} - \bx)}(t).
  \end{equation*}
  By Theorem \ref{main1} and Equation \eqref{slice_vol_eq},
  \begin{equation*}
    \rcount{(B^TB)^{-1}B^T(\polyP_{U, \bx} - \bx)}(t) = \frac{\vol_U(\polyP_{U,\bx}-\bx)}{\det(\Omega)\zeta(n)} t^{n-k} + \bigo(t^{n-k-1}) + \bigo(t \ln t).
  \end{equation*}
  Thus 
  \begin{align*}
    \rcount{S, \polyP}(t) &= \sum_{\bx \in t\polyP_U \cap \Omega} \rcount{\polyP, \bx}^{\Omega}(t)\\
    &= \sum_{\bx \in t\polyP_U \cap \Omega}\left(\frac{\vol_V((t\polyP)_{V,\bx}-\bx)}{\det(\Lambda)\zeta(n)} + \bigo(t^{n-k-1}) + \bigo(t \ln t)\right)\\
    &= \frac{\vol(\polyP)}{\zeta(n)}t^n + \bigo(t^{n-1}),
  \end{align*}
  which completes the proof convex polytopes.
  
  We can prove the theorem for an arbitrary polytope with rational vertices in the same manner as the proof of Theorem \ref{main1}.
\end{proof}

As was mentioned in the introduction the case when \(k = n-1\) is fundamentally different than the case when \(k < n-1\).
This can be observed from Equation \eqref{prim_cross_eq}.
When \(k<n-1\), \(\Omega\) is a rank \(n-k \geq 2\) dimensional lattice and thus
\begin{equation*}
  \Omega \setminus \bigcup_{d=2}^\infty d\Omega
\end{equation*}
is an infinite subset of \(\Omega\).
However when \(k=n-1\), \(\Omega = \bbz \bb_n\) and thus
\begin{equation*}
  \Omega \setminus \bigcup_{d=2}^\infty d\Omega = \{-\bb_n, \bb_n\}.
\end{equation*}
As such, when \(S = \{\lst{\ba}{1}{n-1}\}\),
\begin{equation*}
  R_{S, \polyP}(t) = \#\{\bz \in t\polyP \cap \bbz^n: \bz = \bx \pm \bb_n, \bx \in \Lambda \} = \#(\polyP_{V, \bb_n} \cup \polyP_{V, -\bb_n}) \cap \bbz^n.
\end{equation*}
Since \(\polyP_{V, \bb_n}\) and \(\polyP_{V, -\bb_n}\) are disjoint,
\begin{equation}
  R_{S, \polyP}(t) = \#\polyP_{V, \bb_n}\cap \bbz^n +  \#\polyP_{V, -\bb_n}\cap \bbz^n.
\end{equation}
Thus
\begin{equation}
  R_{S, \polyP}(t) = \ehrh{(A^TA)^{-1}A^T(\polyP_{V, \bb_n} - \bb_n)}(t) + \ehrh{(A^TB)^{-1}B^T(\polyP_{V, \bb_n} - \bb_n)}(t)
\end{equation}

\bibliography{refs}
\bibliographystyle{plain}

\appendix
\section{Proof of lemma \ref{zeta_lem}}\label{append}
\begin{proof}
    Since \(\lfloor t/d \rfloor \leq t/d\)
  \begin{align*}
    \sum_{d=1}^t \mu(d) \left\lfloor\frac{t}{d}\right\rfloor &\leq \sum_{d=1}^t \frac{t}{d}\\
    &\leq 1+ \int_1^t \frac{t}{x} dx\\
    &= 1 + t\ln t.
  \end{align*}
  Likewise \(\lfloor t/d \rfloor = \lceil \frac{t-d+1}{d}\rceil\geq \frac{t-d+1}{d}\), thus
  \begin{align*}
    \sum_{d=1}^t \mu(d) \left\lceil\frac{t-d+1}{d}\right\rceil &\geq \sum_{d=1}^t \mu(d) \left(\frac{t+1}{d} - 1\right)\\
    &\geq -t -\left(1 +\int_1^t \frac{t+1}{x} dx\right)\\
    &= -(t+1)(1+\ln t).
  \end{align*}
  For \(n \geq 2\)
  \begin{align*}
    \sum_{d=1}^t \mu(d) \left\lfloor\frac{t}{d}\right\rfloor^n &\leq \sum_{d=1}^t \mu(d) \left(\frac{t}{d}\right)^n\\
    &= t^n \left[\sum_{d=1}^\infty \frac{\mu(d)}{d^n} + \sum_{d=t+1}^\infty \frac{\mu(d)}{d^n}\right]\\
    &\leq t^n \left[\sum_{d=1}^\infty \frac{\mu(d)}{d^n} + \int_{t}^\infty \frac{1}{x^n} dx\right]\\
    &= \frac{t^n}{\zeta(n)} + (n-1)t.
  \end{align*}
  Likewise
  \begin{align*}
    \sum_{d=1}^t \mu(d) \left\lfloor\frac{t}{d}\right\rfloor^n &= \sum_{d=1}^t \mu(d) \left\lceil\frac{t-d+1}{d}\right\rceil^n\\
    &\geq \sum_{d=1}^t \mu(d) \left(\frac{t-d+1}{d}\right)^n\\
    &= \sum_{d=1}^t \sum_{k=0}^n \mu(d)\binom{n}{k} \frac{(t+1)^{n-k}(-1)^k}{d^{n-k}}\\
    &\geq \sum_{d=1}^t \sum_{k=0}^{n-2} \mu(d)\binom{n}{k} \frac{(t+1)^{n-k}(-1)^k}{d^{n-k}} - n\sum_{d=1}^t \frac{t+1}{d} - t\\
    &\geq \sum_{k=0}^{n-2} (-1)^k\binom{n}{k} \sum_{d=1}^t\mu(d)\frac{(t+1)^{n-k}}{d^{n-k}} - n(1+ \ln t) - t.
  \end{align*}
  Then
  \begin{align*}
    \sum_{d=1}^t\mu(d)\frac{(t+1)^{n-k}}{d^{n-k}} &= \sum_{d=1}^\infty\mu(d)\frac{(t+1)^{n-k}}{d^{n-k}}- \sum_{d=t+1}^\infty\mu(d)\frac{(t+1)^{n-k}}{d^{n-k}}\\
    &\geq \sum_{d=1}^\infty\mu(d)\frac{(t+1)^{n-k}}{d^{n-k}}- 1-\sum_{d=t+2}^\infty\mu(d)\frac{(t+1)^{n-k}}{d^{n-k}}\\
    &\geq \frac{(t+1)^{n-k}}{\zeta(n-k)} - 1-\int_{t+1}^\infty \frac{(t+1)^{n-k}}{x^{n-k}}dx\\
    &= \frac{(t+1)^{n-k}}{\zeta(n-k)} -(n-k).
  \end{align*}
  Finally
  \begin{align*}
    \sum_{d=1}^t \mu(d) \left\lfloor\frac{t}{d}\right\rfloor^n &\geq  \sum_{k=0}^{n-2} (-1)^k\binom{n}{k} \left(\frac{(t+1)^{n-k}}{\zeta(n-k)} -(n-k)\right) - n(1+ \ln t) - t\\
    &\geq  \sum_{k=0}^{n-2} (-1)^k\binom{n}{k} \left(\frac{(t+1)^{n-k}}{\zeta(n-k)}\right) -\sum_{k=0}^{n}(n-k)\binom{n}{k} - n(1+ \ln t) - t\\
    &=  \sum_{k=0}^{n-2} \binom{n}{k} \frac{(t+1)^{n-k}(-1)^k}{\zeta(n-k)} -n2^{n-1} - n(1+ \ln t) - t.
  \end{align*}
\end{proof}
\end{document}